\documentclass[a4paper,12pt]{amsart}

\usepackage[english]{babel}
\usepackage{tikz}
\usetikzlibrary{positioning,arrows,cd}
\usepackage{amsmath,amssymb,amsthm}
\usepackage{enumitem}
\usepackage{verbatim}
\usepackage{xcolor}

\newtheorem{theorem}{Theorem}[section]
\newtheorem{proposition}[theorem]{Proposition}
\newtheorem{lemma}[theorem]{Lemma}
\newtheorem{corollary}[theorem]{Corollary}

\theoremstyle{definition}
\newtheorem{definition}[theorem]{Definition}

\theoremstyle{remark}
\newtheorem{remark}[theorem]{Remark}

\newtheorem*{GOconjecture}{Grunewald--O'Halloran Conjecture}

\theoremstyle{plain}
\newtheorem*{mainthm}{Theorem}
\newtheorem*{maincor}{Corollary}

\numberwithin{equation}{section}

\newcommand{\Der}{\operatorname{Der}}

\newcommand{\Inn}{\operatorname{Inn}}

\newcommand{\Aut}{\operatorname{Aut}}
\newcommand{\Hom}{\operatorname{Hom}}
\newcommand{\End}{\operatorname{End}}

\newcommand{\Nil}{\operatorname{nilrad}}
\newcommand{\Rad}{\operatorname{rad}}
\newcommand{\ad}{\operatorname{ad}}
\newcommand{\spann}{\operatorname{span}}
\newcommand{\GL}{\operatorname{GL}}

\newcommand{\hder}{\operatorname{Der_{\frac{1}{2}}}}
\newcommand{\im}{\operatorname{im}}

\newcommand{\C}{\mathbb{C}}

\newcommand{\f}{\mathfrak{f}}
\newcommand{\g}{\mathfrak{g}}

\newcommand{\bb}{\mathfrak{b}}

\usepackage[pdfpagelabels]{hyperref}

\AtBeginDocument{%
   \def\MR#1{}
}

\begin{document}

\title{Counterexamples to the Grunewald--O'Halloran conjecture}

\author[A. Fernández Ouaridi]{Amir Fernández Ouaridi} \address{Amir Fernández Ouaridi \newline \indent Departamento de Geometría y Topología, Universidad de Sevilla, Sevilla, Spain.} \email{amir.fernandez.ouaridi@gmail.com}

\author[Bakhrom Omirov]{Bakhrom Omirov}
\address{Bakhrom Omirov \newline \indent
Institute for Advanced Study in Mathematics,
Harbin Institute of Technology, Harbin 150001, China \newline \indent
Suzhou Research Institute, Harbin Institute of Technology, Harbin  215104, Suzhou, China}
\email{{\tt omirovb@mail.ru}}


\begin{abstract}
In 1993, Grunewald and O'Halloran conjectured that every
complex nilpotent Lie algebra of dimension $n>1$ is a
degeneration of a nonisomorphic Lie algebra, meaning that
its orbit under the change-of-basis action of $\GL_n(\C)$
is contained in the Zariski closure of a distinct orbit.
We disprove this conjecture in every dimension $n\geq10$
by constructing an explicit two-parameter family of
nilpotent Lie algebras of maximal nilpotency index.
Our counterexamples arise from a more general structural
result that characterizes a geometric property of orbits
in purely algebraic terms. Specifically, for $n\geq 10$,
a positive filtered deformation $\mathfrak g$ of the
truncated Witt algebra $\mathfrak w_n$ is not a degeneration
of any nonisomorphic Lie algebra if and only if $\mathfrak g$
and each of its codimension-one ideals admit only nilpotent
derivations.
We further classify all negative filtered deformations
of $\mathfrak w_n$ and prove that every non-nilpotent
Lie algebra degenerating to $\mathfrak w_n$ is isomorphic
to one of these deformations.
\end{abstract}

\maketitle


\section{Introduction}
\label{sec:introduction}

The geometric study of Lie algebra structures, initiated
by Nijenhuis and Richardson~\cite{NR} and
Vergne~\cite{Vergne}, is concerned with the natural
action of the general linear group on the variety of
Lie algebra laws. The orbits of this action correspond
to isomorphism classes of Lie algebras, and two fundamental
questions arise: which orbits are open, and which are
contained in the closures of other orbits?
For nilpotent Lie algebras, these questions led to two
longstanding conjectures. In 1970, Vergne~\cite{Vergne}
conjectured that no nilpotent Lie algebra of dimension
greater than one is rigid (i.e., has an open orbit). In 1993, Grunewald and O'Halloran~\cite{GO93}
suggested the following stronger conjecture.

\begin{GOconjecture}
\label{GOconjecture}
Every finite-dimensional nilpotent Lie algebra of dimension
greater than one is a proper degeneration of another
Lie algebra.
\end{GOconjecture}

Over the past decades, substantial evidence has
accumulated in support of the Grunewald--O'Halloran
conjecture. It has been verified for all nilpotent
Lie algebras of dimension at most seven \cite{Burde05,HGT} and for filiform
Lie algebras of dimensions eight and
nine~\cite{HMV22,HGT14}.
Beyond these low-dimensional results,
Herrera-Granada and Tirao~\cite{HGT} established the
conjecture for every nilpotent Lie algebra that is not
characteristically nilpotent.
Thus, the search for
counterexamples naturally leads to the class of
characteristically nilpotent Lie algebras,  in which all derivations are
nilpotent. The first examples were
exhibited by Dixmier and Lister~\cite{DL}. 

However, characteristic nilpotence alone does not preclude
proper incoming degenerations, as shown by Burde~\cite{Burde99},
who constructed such degenerations between characteristically
nilpotent filiform Lie algebras.
A stronger condition had already emerged in the study of
rigidity. Carles~\cite{Carles} proved that a rigid nilpotent
Lie algebra must be characteristically nilpotent, as must
each of its codimension-one ideals. We refer to this
property as strong characteristic nilpotence. Its relevance
to the Grunewald--O'Halloran conjecture is further suggested
by the construction of nontrivial linear deformations from
non-nilpotent derivations of codimension-one ideals,
introduced in~\cite{GO93} and further developed in~\cite{HGT}.

The first examples
of strongly characteristically nilpotent Lie algebras
are provided by the family $\f_n$, introduced by
Burde, Eick and de Graaf~\cite{BEdG}.
Herrera-Granada, Tirao and Vera~\cite{HGTV} subsequently
showed that strong characteristic nilpotence is not
sufficient for rigidity by exhibiting a non-trivial
filiform deformation of a member of this family.
This raises the question of whether strong characteristic
nilpotence can instead characterize the absence of
proper incoming degenerations.

In this paper, we show that this is indeed the case
within a distinguished class of filiform Lie algebras:
the positive filtered deformations of the truncated
Witt algebra $\mathfrak w_n$. These are obtained by
adding terms of strictly positive weight to the graded
Lie bracket of $\mathfrak w_n$, and have been studied in the literature, notably by
Millionshchikov~\cite{Millionshchikov2006}. Our result provides an intrinsic algebraic characterization of a geometric property of orbit closures.
The relevant background on degenerations, characteristic
nilpotence and filtered deformations is recalled in
Section~\ref{sec:pre}.

\begin{mainthm}\label{thm:main}
Let $L$ be a positive filtered deformation of the truncated
Witt algebra $\mathfrak w_n$, with $n\geq10$.
Then every degeneration to $L$ is trivial if and only if
$L$ is strongly characteristically nilpotent.
\end{mainthm}

In Section~\ref{sec:family}, we construct an explicit
two-parameter family $\bb_n(\alpha,\beta)$ of strongly
characteristically nilpotent positive filtered
deformations of $\mathfrak w_n$ in every dimension
$n\geq10$. The members of this family are non-rigid,
even in the variety of nilpotent Lie algebras.
Applying our theorem to this family yields the
following consequence.

\begin{maincor}
The Grunewald--O'Halloran conjecture fails for any
dimension $n\geq10$.
\end{maincor}

By the results in~\cite{HMV22, HGT14, HGT},
dimension ten is the smallest dimension in which a
filiform Lie algebra can be a counterexample to the
conjecture. Moreover, our theorem
reveals that counterexamples already exist in the literature. Indeed, the algebras
$\f_n$, $n\geq13$, are strongly characteristically
nilpotent~\cite{HGTV} and are positive filtered
deformations of $\mathfrak w_n$~\cite{BDB21}.
Thus, none admits a proper incoming degeneration.

The starting point of our proof is that every positive
filtered deformation of $\mathfrak w_n$ degenerates
to $\mathfrak w_n$ itself. This observation leads us to study
the Lie algebras that admit $\mathfrak w_n$ as a
degeneration.
In Section~4, we obtain a complete classification
of the negative filtered deformations of $\mathfrak w_n$.
In particular, these deformations are all solvable
and, in each dimension $n\geq10$, there are only
finitely many of them up to isomorphism.
We then show in Section~\ref{sec:reduction} that every
non-nilpotent Lie algebra degenerating to $\mathfrak w_n$
is isomorphic to one of these deformations.
Thus, despite the abundance of positive filtered
deformations of $\mathfrak w_n$, there are only finitely
many possible non-nilpotent sources of degenerations
to them.

We exploit this finiteness in Section~\ref{sec:exclusion}
to study degenerations to the family $\bb_n(\alpha,\beta)$.
Proper degenerations from nilpotent Lie algebras are
excluded by comparing the dimensions of their derivation
algebras, while the classification of negative filtered
deformations allows us to exclude all non-nilpotent
sources. Consequently, every degeneration to a member
of the family $\bb_n(\alpha,\beta)$ is trivial.

Finally, in Section~\ref{sec:theorem}, we establish the
main theorem by showing that every strongly
characteristically nilpotent positive filtered deformation
of $\mathfrak w_n$ admits a quotient isomorphic to
$\bb_m(\alpha,\beta)$ for some $10\leq m\leq n$.
By transporting ideals along degenerations, we reduce
the exclusion of non-nilpotent sources to the corresponding
result for the family $\bb_m(\alpha,\beta)$. The converse is established
by constructing an explicit proper degeneration from
a solvable Lie algebra whenever strong characteristic
nilpotence fails.

\section{Preliminaries}
\label{sec:pre}

Throughout the paper, all Lie algebras and vector spaces are
finite-dimensional over $\C$. Given a Lie algebra $A$,
we denote its center, radical, nilradical, space of derivations and space of ${\frac{1}{2}}$-derivations
by $Z(A)$, $\Rad(A)$, $\Nil(A)$, $\Der(A)$ and $\Der_{\frac{1}{2}}(A)$, respectively. We write $\Inn(A)=\ad(A)$ for the ideal of inner
derivations and denote by $H^i(A,M)$ the $i$-th
Chevalley--Eilenberg cohomology group of $A$ with
coefficients in an $A$-module $M$.
For $A=(V,\mu)$, let $\partial_\mu$ denote the
corresponding differential with adjoint coefficients.
In particular, the space of $2$-coboundaries is
$B^2(A,A)=\partial_\mu(\End(V))$.
The lower
central and derived series of $A$ are defined inductively by
\[
 \gamma_1(A)=A,\qquad
 \gamma_{r+1}(A)=[A,\gamma_r(A)],
 \qquad
 A^{(0)}=A,\qquad
 A^{(s+1)}=[A^{(s)},A^{(s)}].
\]
An $n$-dimensional nilpotent Lie algebra $A$ is called
\emph{filiform} if it has nilpotency class $n-1$, or,
equivalently, if $\dim\gamma_r(A)=n-r$ for $2\leq r\leq n$.

\subsection{Degenerations}

Let $V$ be an $n$-dimensional vector space. The set of
alternating bilinear maps $\mu\colon V\times V\to V$
satisfying the Jacobi identity is an affine algebraic
variety, denoted by $\mathcal L_n$, on which $\GL(V)$ acts
by change of basis:
\[
 (\phi\cdot\mu)(x,y)=\phi\mu(\phi^{-1}x,\phi^{-1}y),
 \qquad \phi\in\GL(V),\quad x,y\in V.
\]
We identify a Lie algebra $A$ of dimension $n$ with its law
$\mu_A\in\mathcal L_n$ whenever the underlying vector space
is understood, and denote its orbit by $\mathcal O_A$.
Thus the $\GL(V)$-orbits in $\mathcal L_n$ are precisely
the isomorphism classes.

Given Lie algebras $A$ and $B$ of dimension $n$, we say that $A$ \emph{degenerates} to $B$, and write
$A\rightsquigarrow B$, if $\mu_B\in\overline{\mathcal O_A}$,
where the closure is taken in the Zariski topology.
The degeneration is called \emph{trivial} if $A\cong B$,
and \emph{proper} otherwise. Since algebraic group orbits
are locally closed, the boundary
$\overline{\mathcal O_A}\setminus\mathcal O_A$ consists
of orbits of strictly smaller dimension. Moreover,
we have $\dim\mathcal O_A=n^2-\dim\Der(A)$,
as the Lie algebra of the stabilizer $\Aut(A)$ is $\Der(A)$.
A Lie algebra $A$ is called \emph{rigid} if $\mathcal O_A$
is open in $\mathcal L_n$. Clearly, a rigid Lie algebra
admits no proper incoming degeneration. The converse,
however, need not hold: an orbit may fail to be open
without being contained in the closure of any distinct
orbit. In fact, this distinction is precisely what separates Vergne's conjecture from that of Grunewald and O'Halloran.

Over $\C$, the Zariski and Euclidean closures of
an orbit coincide. Consequently, $A\rightsquigarrow B$
if and only if there exists a sequence of laws isomorphic
to $\mu_A$ converging to $\mu_B$.
In practice, degenerations are often realized by
one-parameter families. Let $\mu_t$
be an algebraic family of Lie algebra laws on $V$ for $t\in\C$.
If, for every $t\neq0$, there exists $g_t\in\GL(V)$ such that
$\mu_t=g_t\cdot\mu_1$, then
\[
 \lim_{t\to0}g_t\cdot\mu_1=\mu_0,
\]
and hence $\mu_1\rightsquigarrow\mu_0$.
Conversely, it is important in our study that an arbitrary
degeneration can also be realized over a formal power
series ring. The following is the orbit-closure criterion
of Grunewald and O'Halloran
\cite[Theorem~1.2]{GO88oc}, in its formal power series
formulation. See for example \cite[Theorem~5.1]{Chouhy}.

\begin{lemma}\label{lem:formal-degeneration}
Let $A$ and $B$ be Lie algebras with underlying vector
space $V$. Then $A\rightsquigarrow B$ if and only if
there exists a Lie algebra law $\mu_t$ on
$V\otimes_{\C}\C[[t]]$ such that
\[
 \mu_t\equiv\mu_B\pmod{t},
 \qquad
 \mu_t=g_t\cdot\mu_A
 \quad\text{for some }g_t\in\GL_n(\C((t))),
\]
where the latter equality is understood after extension
of scalars to $\C((t))$.
\end{lemma}

The following assertions follow from the semicontinuity of
the ranks of the corresponding matrices of structure
constants and from the dimension formula for orbits. For a proof, see \cite[Theorem~1]{Nesterenko}. In particular,
both solvability and nilpotence are preserved under
degeneration.

\begin{lemma}\label{lem:monotone}
Let $A$ and $B$ be Lie algebras such that
$A\rightsquigarrow B$.  Then
\begin{enumerate}[label=\textup{(\arabic*)}]
\item $\dim\gamma_{k}(A)\geq\dim\gamma_{k}(B)$ and
$\dim A^{(r)}\geq\dim B^{(r)}$ for all $k,r$;
\item $\dim Z(A)\leq\dim Z(B)$;
\item $\dim\Der(A)\leq\dim\Der(B)$, and the inequality is strict
whenever $A\not\cong B$;
\item $\dim\Der_{\frac{1}{2}}(A)\leq\dim\Der_{\frac{1}{2}}(B)$.
\end{enumerate}
\end{lemma}

Another useful tool is the following known transport
lemma, which allows us to pass from degenerations of
Lie algebras to degenerations of their ideals and quotients.
For a proof, see \cite[Theorem~1]{Popovych2021}.

\begin{lemma}[Transport lemma]\label{lem:transport}
Let $S\rightsquigarrow M$ and let
$0=I_0\subseteq\cdots\subseteq I_r=S$ be a flag of ideals.
Then there exists a flag of ideals
$0=J_0\subseteq\cdots\subseteq J_r=M$ such that
\[
 I_j/I_i\rightsquigarrow J_j/J_i
 \qquad(0\leq i\leq j\leq r).
\]
\end{lemma}

We shall use the next criterion, due to
Grunewald and O'Halloran \cite{GO88}. 

\begin{lemma}[Borel criterion]\label{lem:borel}
Let $\mathcal B$ be a Borel
subgroup of $\GL(V)$. Then, for any Lie algebra law $\mu$
on $V$, we have 
$\overline{\GL(V)\cdot\mu}
=\GL(V)\cdot\overline{\mathcal B\cdot\mu}$.
In particular, if $\mu$ belongs to a closed
$\mathcal B$-stable subset $\mathcal R$ and
$\mu\rightsquigarrow\lambda$, then
$\GL(V)\cdot\lambda\cap\mathcal R\neq\varnothing$.
\end{lemma}

Finally, the following refinement of Lemma~\ref{lem:borel}
will be useful when the possible degenerations of
the ideals are uniquely determined.

\begin{lemma}\label{lem:borel-flag}
Let $S$ and $M$ be Lie algebras on $V$ admitting a
common complete flag of ideals
$0=I_0\subseteq\cdots\subseteq I_n=V$,
and let $\mathcal B$ be the Borel subgroup of $\GL(V)$
preserving this flag. Assume that, for every $i$ and
every ideal $J$ of $M$,
\[
(I_i,\mu_S)\rightsquigarrow(J,\mu_M)
\quad\Longrightarrow\quad J=I_i.
\]
Then $S\rightsquigarrow M$ if and only if
$\mu_M\in\overline{\mathcal B\cdot\mu_S}$.
\end{lemma}

\begin{proof}
Suppose $S\rightsquigarrow M$. By Lemma~\ref{lem:borel},
there exist $\mu\in\overline{\mathcal B\cdot\mu_S}$
and an isomorphism $\phi:(V,\mu)\to(V,\mu_M)$.
Since the conditions $\nu(V,I_i)\subseteq I_i$
are closed and $\mathcal B$-stable, each $I_i$
is an ideal of $(V,\mu)$. Moreover, since every
element of $\mathcal B$ preserves $I_i$ and
restriction of laws is polynomial, we obtain
\[
(I_i,\mu_S)\rightsquigarrow(I_i,\mu)
\cong(\phi(I_i),\mu_M).
\]
By hypothesis, $\phi(I_i)=I_i$ for every $i$.
Thus $\phi\in\mathcal B$, whence
$\mu_M=\phi\cdot\mu\in\overline{\mathcal B\cdot\mu_S}$.
The converse is immediate.
\end{proof}

\subsection{Characteristic nilpotence}

A Lie algebra $A$ is said to be \emph{characteristically
nilpotent} if every element of $\Der(A)$ is a nilpotent
endomorphism of $A$. Such an algebra is necessarily
nilpotent by Engel's theorem. Since the semisimple
and nilpotent parts in the Jordan decomposition of a
derivation are again derivations, characteristic
nilpotence is equivalent to the absence of nonzero
semisimple derivations. Moreover, the first example of a characteristically nilpotent
Lie algebra was constructed by Dixmier and Lister
\cite{DL}, in response to a question of Jacobson
concerning the existence of nonsingular derivations
of nilpotent Lie algebras \cite{J55}.
The following strengthening of characteristic
nilpotence will be central in our paper.

\begin{definition}
A Lie algebra $A$ is called \emph{strongly characteristically
nilpotent} if both $A$ and every ideal of codimension one
in $A$ are characteristically nilpotent.
\end{definition}

The relevance of this notion to the geometry of Lie
algebra laws goes back to Carles
\cite[Proposition~4.1 and Corollary~4.4]{Carles},
who proved that strong characteristic nilpotence is a
necessary condition for a nilpotent Lie algebra to be
rigid in $\mathcal L_n$.
Its relevance in the study of degenerations
is further suggested by a construction of Grunewald and
O'Halloran \cite{GO88}: a non-nilpotent derivation of a
codimension-one ideal of a nilpotent Lie algebra gives rise
to a linear deformation whose generic member is solvable and
non-nilpotent, but not necessarily to a proper
degeneration. 
The first examples of strongly characteristically nilpotent
Lie algebras are provided by the algebras $\mathfrak f_n$,
$n\geq13$, introduced in \cite{BEdG}; see also \cite{HGTV}.
In this paper, we construct a two-parameter family of such
algebras in every dimension $n\geq10$ and show that none of
its members admits a proper incoming degeneration, thereby
providing counterexamples to the Grunewald--O'Halloran
conjecture.

\subsection{Filtered deformations of the truncated Witt algebra}

Let $\mathfrak w_n$ denote the \emph{truncated Witt algebra},
with basis $X_1,\ldots,X_n$ and Lie bracket
\[
 \mu_{\mathfrak w_n}(X_i,X_j):= [X_i,X_j] :=(j-i)X_{i+j},
\]
where, here and henceforth, $X_k=0$ for $k>n$ unless
otherwise specified. The natural grading of
$\mathfrak w_n$ is determined by the Euler derivation $\delta(X_i)=iX_i$. 

\begin{definition}
A Lie algebra $L$ is called a \emph{positive} (respectively, \emph{negative}) {\it filtered deformation} of $\mathfrak w_n$
if it admits a basis $X_1,\ldots,X_n$ such that
\[
 [X_i,X_j]=(j-i)X_{i+j}+\sum_{k>i+j}c_{ij}^kX_k
 \quad\left(\textrm{resp. } [X_i,X_j]=(j-i)X_{i+j}+\sum_{k<i+j}c_{ij}^kX_k\right),
\]
where $1\leq k\leq n$ in both sums and $X_r=0$ for $r>n$.
\end{definition}

Equivalently, the law of $L$ is obtained from
$\mu_{\mathfrak w_n}$ by adding homogeneous terms
of strictly positive (respectively, strictly negative)
weights. In the positive case, the descending filtration
\[
 F^i=\spann(X_i,\ldots,X_n),
 \qquad 1\leq i\leq n,
 \qquad F^{n+1}=0,
\]
satisfies $[F^i,F^j]\subseteq F^{i+j}$, with
$F^k=0$ for $k>n$, and the associated graded Lie
algebra is naturally isomorphic to $\mathfrak w_n$.
In the negative case, the analogous statement holds
for the ascending filtration
\[
 F_i=\spann(X_1,\ldots,X_i),
 \qquad 1\leq i\leq n,
\]
extended by $F_i=L$ for $i\geq n$ and $F_0=0$.

\begin{remark}\label{rem:degsfd}
Every positive filtered
deformation of $\mathfrak w_n$ is nilpotent. Moreover, every positive (respectively, negative) filtered
deformation $L$ of $\mathfrak w_n$ degenerates to
$\mathfrak w_n$, as follows by taking
$g_t(X_i)=t^iX_i$ (respectively, $g_t(X_i)=t^{-i}X_i$). 
\end{remark}

Let $L$ be a positive filtered deformation of $\mathfrak w_n$,
with $n\geq10$, and fix a basis $X_1,\ldots,X_n$ as in
the definition. For $b\in\C$ and $0\leq k\leq n-2$, put
\begin{equation}\label{eq:app-ideals}
 \begin{gathered}
 I_b=\spann(X_1+bX_2,X_3,\ldots,X_n),\qquad
 I_\infty=\spann(X_2,\ldots,X_n),\\
 H_k=\gamma_{n-k}(L)=\spann(X_{n-k+1},\ldots,X_n).
 \end{gathered}
\end{equation}

\begin{proposition}\label{prop:app-ideals}
The ideals of codimension one in $L$ are precisely
\[
 \{I_b:b\in\C\}\cup\{I_\infty\}.
\]
For each $0\leq k\leq n-2$, $H_k$ is the unique ideal
of dimension $k$.
\end{proposition}


\section{The family \texorpdfstring{$\bb_n(\alpha,\beta)$}{b(n; alpha, beta)}}
\label{sec:family}

We first construct the family $\bb_n(\alpha,\beta)$ of filiform Lie algebras and establish the structural properties
that will be used in the study of incoming degenerations. In particular, we describe their ideal structure,
determine the dimensions of the corresponding derivation algebras, and
show that every member of the family is {strongly
characteristically nilpotent} and non-rigid.

\subsection{Construction of the family}

Throughout this section $n\geq10$ and  $\alpha,\beta\in\C$. Put $g=n-9$.  For $h\in\{g,g+1,g+2\}$, define an alternating
bilinear map $U_h$ by
\[
 U_h(X_i,X_j)=a_{ij}(h)X_{i+j+h},\qquad i<j,
\]
where the only possibly nonzero coefficients (before truncation) are
\begin{alignat}{3}\label{eq:app-coefficients}
 a_{25}(h)&=1,&\qquad a_{34}(h)&=-3,\notag\\
 a_{26}(h)&=\frac{h+6}{2},&
 a_{35}(h)&=-(h+6),\notag\\
 a_{27}(h)&=\frac{5h^2+71h+240}{42},&
 a_{36}(h)&=-\frac{2h^2+41h+159}{21},\notag\\
 a_{45}(h)&=-\frac{13h^2+109h+246}{42}.&&
\end{alignat}

We introduce the two-parameter family
\begin{equation}\label{eq:app-family}
\boxed{ \bb_n(\alpha,\beta)
 =\bigl(\mathfrak w_n,\mu_{\alpha,\beta}\bigr),
 \qquad
 \mu_{\alpha,\beta}
 =\mu_{\mathfrak w_n} +U_g+\alpha U_{g+1}+\beta U_{g+2}.}
\end{equation}

For convenience, we refer to Appendix~\ref{app:multiplication} for the
explicit multiplication table.

\begin{lemma}\label{lem:app-jacobi}
Each $U_h$ is a homogeneous $2$-cocycle of weight $h$
in the Chevalley--Eilenberg complex of $\mathfrak w_n$
with adjoint coefficients, and
\[
 [U_h,U_{h'}]_{\mathrm{NR}}=0
 \qquad h,h'\in\{g,g+1,g+2\}.
\]
Consequently, $\bb_n(\alpha,\beta)$ is a Lie algebra for every 
$n\geq 10$ and 
$\alpha,\beta\in\C$.
\end{lemma}
\begin{proof}
Since $U_h$ has weight $h$, the only possibly nonzero
components of $\partial_{\mu_{\mathfrak w_n}}U_h$ occur
on triples of total weight at most $n-h\leq9$.  The $2$-cocycle condition on the tuple
$(X_1,X_i,X_j)$ gives
\begin{equation}\label{eq:app-cocycle-rec}
 (i+j+h-1)a_{ij}(h)
 =(i-1)a_{i+1,j}(h)+(j-1)a_{i,j+1}(h),
\end{equation}
whenever $1+i+j+h\leq n$.  For triples not
containing $X_1$, the only remaining condition when $h=g$ is the one from
$(X_2,X_3,X_4)$, that is
\[
 a_{27}(h)-2a_{36}(h)+a_{45}(h)=3(h+5).
\]
The coefficients in \eqref{eq:app-coefficients} satisfy these
identities.  Every value of any $U_h$ has index at least
$7+g=n-2\geq8$, whereas $U_h$ vanishes if either argument has
index at least $8$.  Hence every insertion $U_h\circ U_{h'}$
vanishes, proving the asserted compatibility.
\end{proof}

\subsection{Ideals and invariants}

Fix $n\geq10$ and $\alpha,\beta\in\C$, and write
$\bb=\bb_n(\alpha,\beta)$. We retain the notation
of \eqref{eq:app-ideals} for its ideals.
The main structural invariants of $\bb$ and its
ideals are collected in
Table~\ref{tab:app-invariants}.
The assertions concerning the lower central series,
the derived series and the centers follow directly
from the multiplication table.  Here CN stands for characteristically nilpotent.

\begin{table}[!ht]
\centering
\small
\renewcommand{\arraystretch}{1.3}
\setlength{\tabcolsep}{3.6pt}
\begin{tabular}{@{}l|cccccc@{}}
Algebra $A$
 & $\dim A$
 & $\dim\gamma_r(A)\ (r\geq2)$
 & $\dim A^{(s)}$
 & $\dim\Der(A)$
 & $\dim Z(A)$
 & CN\\
\hline
$\bb_n(\alpha,\beta)$ & $n$ & filiform &
 $n+2-2^{s+1}$ & $n+2$ & $1$ & Yes\\
$I_b\ (b\in\C)$ & $n-1$ & filiform &
 $n+2-5\cdot2^{s-1}$ & $n+3$ & $1$ & Yes\\
$I_\infty$ & $n-1$ & $n-2r$ &
 $n+2-6\cdot2^{s-1}$ & $n+6$ & $2$ & Yes\\
$H_{n-2}$ & $n-2$ & $n-3r$ &
 $n+2-2^{s+2}$ & $n+13$ 
 & $3$ & No\\

\end{tabular}
\vspace{4pt}
\caption{Structural invariants of $\bb_n(\alpha,\beta)$
and its distinguished ideals.}
\label{tab:app-invariants}
\end{table}
\vspace{-12pt}

\begin{lemma}\label{lem:app-derivations}
    Every filiform Lie algebra $\g$ of dimension $n\geq10$
admits three nilpotent derivations whose classes in
$\Der(\g)/\Inn(\g)$ are linearly independent.
Moreover, they are simultaneously
strictly triangular with the inner derivations.
\end{lemma}
\begin{proof}
Let $x_0,\ldots,x_{n-1}$ be an adapted basis of $\g$
in the sense of Vergne \cite[p.~103]{Vergne}, so that
$[x_0,x_i]=x_{i+1}$ for $1\leq i\leq n-2$ and
\[
[x_i,x_j]\in\spann(x_{i+j+1},\ldots,x_{n-1})
\]
for $i,j\geq1$, except possibly when $i+j=n-1$,
in which case $[x_i,x_j]\in\C x_{n-1}$.

Set $\Delta_r=\ad(x_0)^r$ for $n-5\leq r\leq n-2$.
A direct verification shows that these maps satisfy
the derivation identity on all pairs of basis vectors
except possibly $(x_1,x_2)$. Both sides
of this identity belong to $\C x_{n-1}$,
so this imposes at most one linear condition. Consequently, we obtain
\[
\dim\bigl(\spann(\Delta_{n-5},\ldots,\Delta_{n-2})
\cap\Der(\g)\bigr)\geq3.
\]
Since the inner derivations vanishing on $x_0$ are
precisely the scalar multiples of $\ad(x_0)$, the space above intersects
$\Inn(\g)$ trivially. Moreover, all these maps are strictly
triangular in the chosen basis.
\end{proof}

\begin{proposition}\label{prop:app-derivations}
The Lie algebra $\bb_n(\alpha,\beta)$ is strongly
characteristically nilpotent.
Moreover, the dimensions
of their derivation algebras are as given in
Table~\ref{tab:app-invariants}.
\end{proposition}
\begin{proof}
The proof of Proposition~\ref{prop:familyiso} below shows
that every automorphism of $\bb$ is triangular in the
basis $X_1,\ldots,X_n$, with diagonal entries $t^i$,
where $t^g=1$. Hence every derivation of $\bb$ is
strictly triangular, and therefore $\bb$ is
characteristically nilpotent.
By Remark~\ref{rem:degsfd}, $\bb\rightsquigarrow\mathfrak w_n$ is proper, since
$\mathfrak w_n$ admits the Euler derivation.
By Lemmas~\ref{lem:monotone} and
\ref{lem:app-derivations}, and
\cite[Corollary~1, p.~115]{Khakimdjanov}, we obtain
\[
 n+2\leq\dim\Der(\bb)<\dim\Der(\mathfrak w_n)=n+3,
\]
whence $\dim\Der(\bb)=n+2$.

For the codimension-one ideals, the result follows
from a direct computation. 
\end{proof}

The following result shows why the coefficient of $U_g$
was normalized to one in the construction of our family.

\begin{proposition}\label{prop:gammacase}
Let $\bb_n(\alpha,\beta,\gamma)$ be the Lie algebra
defined by
\[
 \mu_{\alpha,\beta,\gamma}
 =\mu_{\mathfrak w_n}+\gamma U_g+\alpha U_{g+1}
 +\beta U_{g+2}.
\]
Then $\bb_n(\alpha,\beta,\gamma)$ is strongly
characteristically nilpotent if and only if $\gamma\ne0$.
\end{proposition}
\begin{proof}
Suppose that $\gamma\neq0$. Taking $A_t(X_i)=t^iX_i$,
we obtain
\[
A_t\cdot\mu_{\alpha,\beta,\gamma}
=\mu_{\mathfrak w_n}+\gamma t^gU_g
+t^{g+1}\alpha U_{g+1}+t^{g+2}\beta U_{g+2}.
\]
Choosing $t$ such that $\gamma t^g=1$, we obtain
$\bb_n(\alpha,\beta,\gamma)
\cong\bb_n(t^{g+1}\alpha,t^{g+2}\beta)$,
and the implication follows by 
Proposition~\ref{prop:app-derivations}.
Now, suppose $\gamma=0$.
In $I_0$, consider
\[
Y_1=X_1,\qquad Y_3=X_3+aX_{n-5}+bX_{n-4},
\]
and define $Y_{i+1}=[Y_1,Y_i]/(i-1)$ for $3\leq i<n$.
A direct computation gives
\[
[Y_3,Y_4]
=Y_7-(3\alpha+ac_r)X_{n-1}-(3\beta+bc_{r+1})X_n,
\]
where
\[
c_s=\frac{(s-1)(s^3+15s^2+26s+120)}{120}
\]
and $r=n-8$. Since $r\geq2$, we may choose $a,b$ such that
$[Y_3,Y_4]=Y_7$. The Jacobi identity gives
$[Y_3,Y_5]=2Y_8$, while all other products are Witt
products. Therefore $I_0\cong\spann(X_1,X_3,\ldots,X_n)\subseteq\mathfrak w_n$, which is not characteristically nilpotent.
\end{proof}

\begin{remark}
The families $\mathfrak f_n$ and $\bb_n(\alpha,\beta)$
are disjoint up to isomorphism. Indeed, the derived ideal of
$\bb_n(\alpha,\beta)$ is isomorphic to $\mathfrak w_n^{(1)}$
so it admits a nonzero semisimple derivation, whereas
the derived ideal of $\mathfrak f_n$ is characteristically
nilpotent (see \cite{HGTV}). Therefore, our family does not exhaust the class of strongly
characteristically nilpotent Lie algebras.
\end{remark}

\subsection{Isomorphism classes and non-rigidity}

We classify the algebras $\bb_n(\alpha,\beta)$ up to isomorphism and use orbit dimensions to prove their non-rigidity.

\begin{proposition}\label{prop:familyiso}
Let $n\ge10$. Then  $\bb_n(\alpha,\beta)\cong\bb_n(\alpha',\beta')$ if and only if 
there is some $t\in\C$ such that $t^{g}=1$ and $(\alpha',\beta')=(t\alpha,t^2\beta)$.
\end{proposition}
\begin{proof}
Set $A_t(X_i)=t^iX_i$. Since $A_t$ multiplies each
$U_h$ by $t^h$, \eqref{eq:app-family} gives
\[
A_t\cdot\mu_{\alpha,\beta}
=\mu_{\mathfrak w_n}+t^gU_g+t^{g+1}\alpha U_{g+1}
+t^{g+2}\beta U_{g+2}.
\]
Thus $A_t$ gives the required isomorphism whenever the stated
conditions hold.

Conversely, let $\phi$ be an isomorphism. It preserves the flag
$F^i=\spann(X_i,\ldots,X_n)$.
Its diagonal entries satisfy $a_{j+1}=a_1a_j$ and $a_5=a_2a_3$
by the products $[X_1, X_j]$ and $[X_2, X_3]$. Hence $a_i=t^i$ with $t=a_1$. We will prove that only the diagonal part can change the parameters. 
First, note that $P=\phi A_t^{-1}$ is a unitriangular isomorphism from the
rescaled source to the target.

Write $Y_i=P(X_i)$. At the first positive shift $r\le n-7$, let
$a,b$ be the coefficients of $X_{r+1}$ in $Y_1$ and $X_{r+2}$ in $Y_2$.
Comparing the $X_{r+5}$-coefficients in
\[
(\ad Y_1)^3Y_2=6Y_5=6[Y_2,[Y_1,Y_2]]
\]
gives $(r-2)a=(r-1)b$.
The relation gives $(a,b)=(a-b)(r-1,r-2)$. At shift $r$,
$\ad X_r$ contributes $(1-r,2-r)$ on the two generators.
Thus composing $P$ with $\exp((a-b)\ad X_r)$ cancels both
coefficients. The recursion $Y_{j+1}=[Y_1,Y_j]/(j-1)$ then
shows that the shift $r$ vanishes in every $Y_j$.  

Repeating leaves only shifts greater than $n-7$, which cannot affect
$[X_2,X_5]$. Its last three coefficients therefore give
$(t^g,t^{g+1}\alpha,t^{g+2}\beta)=(1,\alpha',\beta')$,
as required.
\end{proof}

\begin{corollary}\label{cor:familynonrigid}
The orbit of $\bb_n(\alpha,\beta)$ has dimension
$n^2-n-2$. The closure of
the union of these orbits has dimension $n^2-n$.
In particular, every member of the family is non-rigid, even in the variety
of nilpotent Lie algebra laws.
\end{corollary}

By Lemma~\ref{lem:app-derivations}, $n^2-n-2$ is the largest possible
orbit dimension for an $n$-dimensional filiform Lie algebra. The degeneration
$\bb_n(\alpha,\beta)\rightsquigarrow\mathfrak w_n$ drops the dimension
by one, since $\dim\Der(\mathfrak w_n)=n+3$. Hence there is no intermediate orbit.

\section{Negative filtered deformations of
\texorpdfstring{$\mathfrak{w}_n$}{w\_n}}

In this section, we classify the negative filtered
deformations of $\mathfrak w_n$ for $n\geq~10$.

\subsection{Adapted bases}

We begin by showing that every negative filtered deformation
of $\mathfrak w_n$, with $n\geq7$, admits an adapted basis
$X_1,\ldots,X_n$ in which the Lie bracket is uniquely determined
by the three products $[X_1,X_n]$, $[X_2,X_3]$ and $[X_2,X_5]$.

\begin{lemma}\label{lem:adapted-basis}
Let $L$ be a negative filtered deformation of $\mathfrak w_n$.
Then $L$ admits an adapted basis $X_1,\ldots,X_n$ such that
\[
[X_1,X_i]=(i-1)X_{i+1},
\qquad 2\leq i\leq n-1,
\]
and
\[
[X_i,X_j]=(j-i)X_{i+j}
+\sum_{k<i+j}a_{ij}^kX_k,
\]
where $1\leq k\leq n$ and $X_s=0$ for $s>n$.
\end{lemma}

\begin{proof}
Let $X_1,\ldots,X_n$ be a basis of $L$ as in the
definition of a negative filtered deformation.
Set $Y_1=X_1$, $Y_2=X_2$ and $D=\ad(Y_1)$.
Define
\[
Y_i=\frac{1}{(i-2)!}D^{i-2}(Y_2),
\qquad 2\leq i\leq n. 
\]
By induction, we have $Y_i-X_i\in\spann( X_1,\ldots,X_{i-1})$.
Thus the change of basis is unipotent triangular and
preserves the filtration and the induced graded bracket.
The assertion follows.
\end{proof}

\begin{lemma}\label{lem:determination}
Let $L$ be a negative filtered deformation of $\mathfrak w_n$,
with $n\geq 7$. Then $L$ admits an adapted basis $X_1,\ldots,X_n$
satisfying
\[
[X_1,X_i]=(i-1)X_{i+1},
\quad 2\leq i<n,
 \qquad \quad
[X_2,X_3]=X_5+aX_3+bX_2+cX_1.
\]
Moreover, in such a basis, the multiplication of $L$
is uniquely determined by 
\[
[X_1,X_n],\qquad [X_2,X_3],\qquad [X_2,X_5].
\]
\end{lemma}

\begin{proof}
By Lemma~\ref{lem:adapted-basis}, we may assume that
\[
[X_1,X_i]=(i-1)X_{i+1},
\quad 2\leq i<n, \qquad\quad
[X_2,X_3]=X_5+sX_4+aX_3+bX_2+cX_1.
\]
Replacing $X_2$ by $X_2-\frac{s}{2}X_1$ eliminates the
coefficient of $X_4$ without affecting the preceding
normalization. Renaming the coefficients, we obtain
\[
[X_2,X_3]=X_5+aX_3+bX_2+cX_1.
\]

Suppose that $[\cdot, \cdot]$ and $[\cdot, \cdot]'$ are  negative
filtered deformations of $\mathfrak w_n$ on the same
adapted basis, agreeing on the three prescribed products.
Note that they have the same adjoint operator
$D=\ad(X_1)$. The Jacobi identity yields (similarly for $[\, ,\,]'$)
\begin{equation}\label{eq:witt-recurrence}
(i-1)[X_{i+1},X_j]
=D[X_i,X_j]-(j-1)[X_i,X_{j+1}],
\qquad 2\leq i,j<n.
\end{equation}

If the brackets differ, let $m$ be the least integer
such that $[X_i,X_j]\neq[X_i,X_j]'$ for some $i+j=m$.
Suppose first that $m>n+2$. Applying $D$ to both sides of
$[X_{m-n-1},X_n] = [X_{m-n-1},X_n]'$, and using the minimality of $m$, we obtain
\[
[X_{m-n},X_n]=[X_{m-n},X_n]'.
\]
Applying \eqref{eq:witt-recurrence} successively with
$j=m-i-1$ and $i=m-n,\ldots,n-1$, we obtain
\[
[X_i,X_{m-i}]=[X_i,X_{m-i}]',
\qquad m-n\leq i\leq n,
\]
contradicting the choice of $m$. Hence $m\leq n+2$.
We write
\[
U=[X_2,X_{m-2}]-[X_2,X_{m-2}]'.
\]
Proceeding by induction, using \eqref{eq:witt-recurrence}
and the minimality of $m$, we obtain
\begin{equation}\label{eq:formU}
[X_i,X_{m-i}]-[X_i,X_{m-i}]'
=(-1)^{i}\binom{m-4}{i-2}U,
\qquad 2\leq i\leq m-2.
\end{equation}
In particular, we deduce $U\neq0$. If $m$ is even, then $i=m/2$ implies $U=0$. Thus, $m$ must
be odd. Since the brackets agree on $[X_2,X_3]$ and
$[X_2,X_5]$, we have $m\geq9$.

Subtracting the Jacobi identities for the triple
$(X_2,X_3,X_{m-5})$ with respect to the two Lie brackets,
and using the minimality of $m$, we see that all contributions from
the lower-degree terms cancel. We thus obtain
\[
\begin{aligned}
0={}&[X_5,X_{m-5}]-[X_5,X_{m-5}]'
-(m-8)\bigl([X_2,X_{m-2}]-[X_2,X_{m-2}]'\bigr)\\
&+(m-7)\bigl([X_3,X_{m-3}]-[X_3,X_{m-3}]'\bigr).
\end{aligned}
\]
Substituting (\ref{eq:formU}) into the preceding identity yields
\[
\left(
\binom{m-4}{3}+(m-8)+(m-7)(m-4)
\right)U
=\frac{m(m-2)(m-7)}{6}U=0.
\]
Since $m\geq9$, this contradicts $U\neq0$.
Thus the two brackets coincide.
\end{proof}

\begin{remark}
By the proof of Lemma~\ref{lem:determination}, after
extending the sequence by setting $X_{i+1}=DX_i/(i-1)$
for $i\geq n$, every product $[X_i,X_j]$ can be expressed
as $(j-i)X_{i+j}$ plus earlier iterates, with coefficients
determined by $[X_2,X_3]$ and $[X_2,X_5]$.
\end{remark}

Lemma~\ref{lem:determination} reduces the description of
negative filtered deformations of $\mathfrak w_n$ to
$n+9$ structure constants in a fixed normalized basis. There are $n$ from $[X_1,X_n]$,
three from $[X_2,X_3]$ and six from $[X_2,X_5]$.
These constants are not independent. They
are subject to further relations imposed by the Jacobi identity. 

\subsection{Relations among the structure constants}

Throughout this section, let $L$ be a negative filtered
deformation of $\mathfrak w_n$, with $n\geq10$, and let
$X_1,\ldots,X_n$ be an adapted basis as in
Lemma~\ref{lem:determination}. For certain $z_i, a,b,c,q,p,r,h,j,k\in\mathbb{C}$, we have
\begin{equation}\label{eq:structure-constants}
\begin{aligned}
\relax[X_1,X_i]&=(i-1)X_{i+1},\qquad 2\leq i<n, \qquad
[X_1,X_n]=\sum_{\ell=1}^n z_{\ell}X_{\ell},\\
[X_2,X_3]&=X_5+aX_3+bX_2+cX_1,\\
[X_2,X_5]&=3X_7+qX_6+pX_5+rX_4+hX_3+jX_2+kX_1.
\end{aligned}
\end{equation}
The remaining products can be computed as in the proof of
Lemma~\ref{lem:determination}. 

Throughout this section, we write $D=\ad(X_1)$.

\begin{lemma}\label{lem:11q0}
    If $n\geq 11$, then $q=0$. 
\end{lemma}
\begin{proof}
By \eqref{eq:witt-recurrence} and the Jacobi identity
for $(X_2,X_3,X_4)$ and $(X_2,X_3,X_6)$, we have
\[
[X_2,[X_3,X_7]]+[X_3,[X_7,X_2]]+[X_7,[X_2,X_3]]
\equiv \frac{13q}{154}X_{11}
\pmod{\spann( X_1,\ldots,X_{10})}.
\]
Since $n\geq11$, it follows that $q=0$.
\end{proof}

\begin{lemma}\label{lem:qzero-relations}
If $n\geq10$ and $q=0$, then
\begin{equation}\label{eq:NWfive}
p=\frac{5a}{4},\qquad
r=\frac{3b}{4},\qquad
h=\frac{16c-3a^2}{30},\qquad
j=\frac{ab}{26},\qquad
k=\frac{b^2}{16}.
\end{equation}
If $b=0$, then $c=0$ or $c=\frac{3a^2}{16}$,
whereas if $b\neq0$, then
$c=\frac{54a^2}{169}$ and $b^2=\frac{432a^3}{2197}$.
\end{lemma}
\begin{proof}
Using \eqref{eq:witt-recurrence} and the Jacobi identities
for $(X_2,X_3,X_4)$ and $(X_2,X_3,X_6)$, we reduce the Jacobi
identity for $(X_2,X_3,X_7)$ to
\[
\sum_{\ell=1}^{10}f_{\ell} X_{\ell}=0,
\]
where the $f_\ell$ are polynomials in the remaining
structure constants. Solving the equations
$f_{10}=0,\ldots,f_6=0$ yields \eqref{eq:NWfive}.
Substituting \eqref{eq:NWfive} into 
$f_5=0, \ldots, f_3=0$ gives the asserted
possibilities for $(a,b,c)$.   
\end{proof}

\begin{lemma}\label{lem:qnonzero}
If $q\neq0$, then $b=c=j=k=0$.
\end{lemma}

\begin{proof}
Since $q\neq0$, we have $n=10$. Replacing $X_i$ by
$q^{-i}X_i$, we may assume that $q=1$.
Using the Jacobi identities for the tuples $(X_1,X_i,X_j)$
and $(X_2,X_3,X_i)$, with
$i\in\{4,6,7,8,9,10\}$ in the latter case, we obtain
a system of equations in the structure constants.
Solving them yields $
b=c=j=k=0$.  
\end{proof}

\begin{lemma}\label{lem:derived-algebra}
The derived algebra of $L$ satisfies
\[
[L,L]= D(L) +
\spann( bX_2+cX_1,\;jX_2+kX_1).
\]
\end{lemma}
\begin{proof}
Set $M=D(L)+\spann([X_2,X_3],[X_2,X_5])$.
Clearly, $M\subseteq[L,L]$. Since $D(L)\subseteq M$,
equation \eqref{eq:witt-recurrence} gives the relation
\[
(i-1)[X_{i+1},X_j]
\equiv-(j-1)[X_i,X_{j+1}]\pmod M,
\qquad 2\leq i,j<n.
\]
For $j=n$, we similarly have
\[
(i-1)[X_{i+1},X_n]\equiv-[X_i,DX_n]\pmod M.
\]

These relations imply that
$[X_i,L]\subseteq M$ when $[X_{i-1},L]\subseteq M$,
for $3\leq i\leq n$. Hence, 
it suffices to prove that $[X_2,L]\subseteq M$.
Suppose otherwise and let $m$ be the least integer
such that $[X_2,X_{m-2}]\notin M$. In particular,
$m\leq n+2$. Using the relations again, we can prove by induction
\[
[X_i,X_{m-i}]\equiv
(-1)^i\binom{m-4}{i-2}[X_2,X_{m-2}]\pmod M,
\qquad 2\leq i\leq m-2.
\]  

By skew-symmetry and the definition of $M$, we deduce
that $m$ is odd and $m\geq9$.

Moreover, by minimality of $m$ and the previous congruence, every bracket
of smaller index sum belongs to $M$. Hence the Jacobi
identity for $(X_2,X_3,X_{m-5})$ yields, as in the proof
of Lemma~\ref{lem:determination},
\[
\frac{m(m-2)(m-7)}{6}[X_2,X_{m-2}]\in M,
\]
contradicting the choice of $m$. Thus $[L,L]=M$. Since $X_3,\ldots,X_n\in D(L)$,
the statement follows by substituting the expressions
in \eqref{eq:structure-constants}.
\end{proof}

\begin{remark}
Let $\g$ be a finite-dimensional Lie algebra. If there exists $x\in\g$ such that
$[\g,\g]=[x,\g]$, then $\g$ is solvable.
Indeed, passing to the semisimple quotient
$\mathfrak{s}=\g/\Rad(\g)$, we obtain
$\mathfrak{s}=[\bar{x},\mathfrak{s}]$.
Thus $\ad(\bar{x})$ is surjective,
which forces $\mathfrak{s}=0$.
\end{remark}

\begin{proposition}\label{prop:nfdsolv}
Any negative filtered deformation of $\mathfrak w_n$,
for $n\geq10$, is solvable.
\end{proposition}
\begin{proof}
    If $q\neq 0$, by Lemmas~\ref{lem:qnonzero} and~\ref{lem:derived-algebra}
we have $[L,L]=[X_1,L]$, so $L$ is solvable. 
So assume $q=0$. 
By Lemma~\ref{lem:qzero-relations},
we have
\[
\spann( bX_2+cX_1,jX_2+kX_1)
=\spann( (ab+j)X_2+(ac+k)X_1).
\]
Indeed, if $b=0$, then $j=k=0$, and $c\neq0$ implies $a\neq0$.
If $b\neq0$, then $a\neq0$ and
\[
jX_2+kX_1=\frac{a}{26}(bX_2+cX_1).
\]
Moreover, by \eqref{eq:structure-constants}, we have
\[
[X_2,[X_2,X_3]]
\equiv (ab+j)X_2+(ac+k)X_1\pmod{D(L)}.
\]
Thus, Lemma~\ref{lem:derived-algebra} yields
$[L,L]=[X_1,L]+\spann([X_2,[X_2,X_3]])$.

Let $\kappa$ be the Killing form of $L$. By invariance, we have
\[
\kappa(X_1,[X_1,L])=0,\qquad
\kappa(X_1,[X_2,[X_2,X_3]])
=\kappa(X_3,[X_2,X_3])=0.
\]
Consequently, $\kappa(X_1,[L,L])=0$, and hence,
by invariance, $[X_1,L]\subseteq\ker\kappa$.
Since $\ker\kappa$ is an ideal and $X_3=[X_1,X_2]$,
we obtain
\[
[L,L]=[X_1,L]+\spann([X_2,[X_2,X_3]])
\subseteq\ker\kappa.
\]
Therefore, $L$ is solvable by Cartan's criterion.
\end{proof}

\subsection{The classification}

We write $e_1, \ldots, e_m$ for the usual basis of $\mathfrak w_m$ in this section. Write $\delta(e_i)=ie_i$ for the Euler derivation of
$\mathfrak w_m$. For $n\geq10$, set 
\begin{equation*}\label{eq:Ks}
 \begin{gathered}
 K_1=\spann( e_1,e_3,\ldots,e_n)
\subseteq\mathfrak w_n,\qquad
 K_2=\spann( e_2,\ldots,e_n)
\subseteq\mathfrak w_n,\\
 K_3=\spann( e_2,\ldots,e_{n+1})/
\C e_n,
 \end{gathered}
\end{equation*}
where the quotient defining $K_3$ is taken in
$\mathfrak w_{n+1}$. Clearly, the Euler derivation $\delta$
restricts to $K_1$ and $K_2$ and induces a derivation
of $K_3$, which we also denote by $\delta$. In fact, it is easy to show that $\C\delta$ is a maximal torus in each case.

\begin{theorem}\label{thm:negative-classification}
Let $L$ be a negative filtered deformation of
$\mathfrak w_n$, with $n\geq10$, and let
$N=\Nil(L)$.
Then $L$ is isomorphic to exactly one of the
next Lie algebras.
\begin{enumerate}[label=\textup{(\roman*)}]
\item The truncated Witt algebra $\mathfrak w_n$.

\item A one-dimensional solvable extension
$L=\C h\ltimes N$, where the possible
nilradicals and the action of $h$ are given by
\[
\begin{array}{c|ccccc}
N
& \mathfrak w_{n-1}
& \mathfrak w_{n-2}\oplus\C
& K_1 & K_2 & K_3\\
\hline
\ad(h)|_N
& \delta & \delta\oplus0
& \delta & \delta & \delta
\end{array}
\]

\item A two-dimensional solvable extension
\[
L=(\C h_1\oplus\C h_2)
\ltimes(\mathfrak w_p\oplus\mathfrak w_r),
\]
where $p+r=n-2$ and $1\leq p\leq r$.
The commuting elements $h_1,h_2$ act on the
nilradical by $\delta\oplus0$ and $0\oplus\delta$,
respectively.

\item If $n=10$, one of the exceptional
two-dimensional solvable extensions of the
eight-dimensional nilpotent Lie algebras
$M_1,M_2,M_3,M_4$ in Appendix~\ref{exceptional}.
\end{enumerate}

Moreover, they are all negative filtered deformations of $\mathfrak w_n$ and the isomorphism
class of each is uniquely determined by that of its nilradical.
\end{theorem}

\begin{proof}

Let $L$ be a negative filtered deformation of $\mathfrak w_n$
with an adapted basis $X_1,\ldots,X_n$ and multiplication
as in \eqref{eq:structure-constants}.
The change of basis $X_i\mapsto s^iX_i$, with
$s\in\C^*$, preserves the adapted form of the
multiplication and transforms the parameters
$(q,a,b,c)$ into $(sq,s^2a,s^3b,s^4c)$. 
Thus, by Lemmas~\ref{lem:11q0}, \ref{lem:qzero-relations}
and~\ref{lem:qnonzero}, we may assume that one of the
following five cases holds:
{\small
\[
\renewcommand{\arraystretch}{1.6}
\setlength{\arraycolsep}{3pt}
\begin{array}{c|c|c|c}
 & (q,a,b,c) & [X_2,X_3] & [X_2,X_5] \\
\hline
\mathrm{I}
& (0,0,0,0)
& X_5
& 3X_7
\\
\hline
\mathrm{II}
& (0,\frac43,0,0)
& X_5+\frac43X_3
& 3X_7+\frac53X_5-\frac8{45}X_3
\\\hline
\mathrm{III}
& (0,4,0,3)
& X_5+4X_3+3X_1
& 3X_7+5X_5\\\hline
\mathrm{IV}
& (0,\frac{13}{3},-4,6)
& X_5+\frac{13}{3}X_3-4X_2+6X_1
& 3X_7+\frac{65}{12}X_5-3X_4+\frac{119}{90}X_3-\frac23X_2+X_1
\\\hline
\mathrm{V}
& (1,a,0,0)
& X_5+aX_3
& 3X_7+X_6+pX_5
+rX_4+hX_3
\end{array}
\]
}

Put $M=[L,L]$ and $D=\ad X_1$. Write $X_{i+1}=DX_i/(i-1)$ for $i\geq n$. 
The induction in the proof of Lemma~\ref{lem:determination}
expresses $[X_i,X_j]$ as $(j-i)X_{i+j}$ plus earlier
iterates, with coefficients determined by the two
products in the table. 

Notice that since this induction uses only
\eqref{eq:witt-recurrence}, skew-symmetry and the Jacobi
identity, it shows that a Lie algebra with basis 
$Y_1,\ldots,Y_n$ with
$[Y_1,Y_i]=(i-1)Y_{i+1}$ for $2\leq i<n$ is a negative
filtered deformation of $\mathfrak w_n$ whenever the
products $[Y_2,Y_3]$ and $[Y_2,Y_5]$ agree with the Witt products modulo terms of lower
degree.  

\medskip
\noindent\underline{Case I.}
The two products in the table are Witt products, so the recursion gives $[X_i,X_j]=(j-i)X_{i+j}$ for $i,j\geq2$, by Lemma~\ref{lem:determination}.
Since $X_n\in M$, the operator $\ad(X_n)$ is nilpotent.
Moreover, $\ad(X_n)^r(X_1)$ is a nonzero scalar
multiple of $X_{rn+1}$. Thus the sequence of iterates
vanishes. Hence, $D$ is nilpotent and, since
the last nonzero iterate is central, $\dim\ker D\geq2$.
Consequently, $D^{n-1}X_2=0$, so $[X_1,X_n]=DX_n=0$. Hence, we deduce
$L\cong\mathfrak w_n$.

\medskip
\noindent\underline{Case II.}
Choose $s$ large enough that $L^{(s)}=0$
and $R=2^s-2\geq n$.
In the direct sum $S$ of two copies of
$\C e_0\ltimes_\delta\mathfrak w_R$, take
\[
Y_1=(2e_0,-2e_0),\qquad Y_2=(v,v),\qquad
v=2e_0+4\sum_{i=1}^R e_i.
\]
Define $Y_{i+1}=[Y_1,Y_i]/(i-1)$ for $i\geq2$.
Since the eigenvalues of $\ad Y_1$ on $[S,S]$
are $\pm2, \pm4, \ldots,\pm2R$ and $Y_3$ has a nonzero
component in each eigenspace, a Vandermonde argument
shows that $Y_3,\ldots,Y_{2R+2}$ form a basis of $[S,S]$.
Moreover, $Y_1$ and $Y_2$ are linearly independent
modulo $[S,S]$. Thus $Y_1,\ldots,Y_{2R+2}$ form
a basis of $S$.
A direct computation gives
\[
[Y_2,Y_3]=Y_5+\frac43Y_3,\qquad
[Y_2,Y_5]=3Y_7+\frac53Y_5-\frac8{45}Y_3.
\]

By the argument in the proof of
Lemma~\ref{lem:determination}, for all $i,j\geq2$,
the products $[X_i,X_j]$ and $[Y_i,Y_j]$ are expressed
as linear combinations of $X_1,\ldots,X_{i+j}$ and
$Y_1,\ldots,Y_{i+j}$, respectively, with the same coefficients.

Define the linear map $\phi:S\to L$ by $Y_i\mapsto X_i$
for $1\leq i\leq2R+2$. Clearly, $\phi$ is surjective.
To prove that it is a Lie algebra homomorphism, by the
preceding bracket expressions it suffices to show that
$\phi(Y_i)=X_i$ for all $i\geq1$.
We only need to verify that $\phi(Y_{2R+3})=X_{2R+3}$,
since then $\phi([Y_1,y])=D\phi(y)$ holds on the basis
of $S$, and the recurrence gives the remaining equalities.

To this end, starting with $X_3\in L^{(1)}$, apply the map
$w\mapsto[w,Dw]$ a total of $s-1$ times. The resulting
element belongs to $L^{(s)}=0$. At each step, an expression
with formal leading term $cX_j$ gives an expression with
leading term $(j-1)c^2X_{2j+1}$. Thus we obtain a linear
relation between $X_{2R+3}$ and the preceding iterates,
since $2^{s+1}-1=2R+3$.
Applying the same procedure to $Y_3$, with $\ad Y_1$
in place of $D$, gives an expression with the same
coefficients. This expression also vanishes, since
the $s$-th derived algebra of each factor of $S$ is
contained in $\spann(e_i:i\geq2^s-1)=0$.
Solving both relations for their last iterates gives
$\phi(Y_{2R+3})=X_{2R+3}$, as required.
Consequently, $\phi$ is a surjective Lie algebra
homomorphism.

Let $J$ be the kernel of the restriction of $\phi$
to either factor. Since $J$ is invariant under
$\ad e_0$, whose eigenspaces are one-dimensional,
$J$ is spanned by a subset of $\{e_0,\ldots,e_R\}$.
If $e_0\in J$, then $[e_0,e_i]=ie_i$ gives $e_i\in J$
for every $i$, and the image of the factor is zero.
Suppose that $e_0\notin J$. If $e_1\notin J$, then
the products $[e_1,e_j]=(j-1)e_{j+1}$, for $2\leq j<R$,
imply that
$J=\spann(e_{m+1},\ldots,e_R)$,
where $m$ is the largest integer such that $e_m\notin J$.
Thus the image is isomorphic to
$\C e_0\ltimes_\delta\mathfrak w_m$.
If $e_1\in J$, the same products imply 
$e_3,\ldots,e_R\in J$. Thus the image is one-dimensional or isomorphic to
$\C e_0\ltimes_\delta\mathfrak w_1$, after replacing
$e_0$ by $\frac12e_0$ in the latter case.

The two images commute and at least one is
nonabelian. Since each nonabelian image is
centerless, their intersection is zero.
If both are nonabelian, we have \textup{(iii)}.
Otherwise, the other image is zero or a central
line, giving the first two in \textup{(ii)}.

Conversely, in each of these algebras, define $Y_1,Y_2$
and the subsequent iterates as above, with the sums
restricted to the corresponding Witt factors.
The same Vandermonde argument and the recurrence show
that $Y_1,\ldots,Y_n$ form a basis. The preceding bracket
expressions show they are negative
filtered deformations of $\mathfrak w_n$.

\medskip
\noindent\underline{Case III.}
Observe  $X_1\in M$ by the first product. Since $L$ is solvable, it follows that
$M=\spann( X_1,X_3,\ldots,X_n)$
is nilpotent, so $DX_n\in\gamma_{n-1}(M)=0$. 
In the solvable extension $\C e_0\ltimes_\delta
\mathfrak w_n$, consider 
$S=\C(e_0+e_2)\ltimes K_1$.
The basis of $S$ given by
\[
Y_1=e_1,\qquad Y_2=e_0+e_2,\qquad
Y_3=e_3-e_1,\qquad Y_i=e_i\quad 4\leq i\leq n
\]
satisfies
$[Y_1,Y_i]=(i-1)Y_{i+1}$ for $2\leq i<n$.
A direct computation on $S$ gives
\[
\relax[Y_1,Y_n]=0, \qquad 
[Y_2,Y_3]=Y_5+4Y_3+3Y_1,\qquad 
[Y_2,Y_5]=3Y_7+5Y_5.
\]
In this basis, the brackets agree with the Witt brackets
modulo terms of lower degree. Thus $S$ is a negative
filtered deformation of $\mathfrak w_n$ and, by
Lemma~\ref{lem:determination}, $L\cong S$.
Since the automorphism $\exp(-\frac12\ad(e_2))$
of the ambient algebra preserves $K_1$ and sends
$e_0$ to $e_0+e_2$, we conclude
$L\cong\C e_0\ltimes_\delta K_1$.

\medskip
\noindent\underline{Case IV.}
The first product gives $Y_2=X_2-\frac32X_1\in M$.
Define
\[
Y_{i+1}=\frac{DY_i-iY_i}{i-1},\qquad i\geq2.
\]
Then $Y_i$ is $X_i$ plus earlier iterates. A direct computation gives
\[
[Y_2,Y_3]=Y_5,\qquad [Y_2,Y_5]=3Y_7.
\]
Moreover, the Jacobi identity yields
\[
(i-1)[Y_{i+1},Y_j]+(j-1)[Y_i,Y_{j+1}]
=(D-(i+j)\mathrm{id})[Y_i,Y_j].
\]
Since the products $(j-i)Y_{i+j}$ satisfy the same
recurrence, the argument in the proof of
Lemma~\ref{lem:determination}, applied to the extended
sequence, gives
\[
[Y_i,Y_j]=(j-i)Y_{i+j},\qquad i,j\geq2.
\]

Since $M$ is nilpotent and $Y_2,Y_3\in M$, the equality
\[
(\ad Y_2)^r(Y_3)=(2r-1)!!\,Y_{2r+3}
\]
implies that $Y_{2r+3}=0$ for some $r$ and all subsequent vectors vanish.
Put $R=2r+2$.

In the solvable extension
$\C e_0\ltimes_\delta\mathfrak w_R$, consider
the subalgebra
\[
S=\C(e_0+e_1)\ltimes\spann(e_2,\ldots,e_R).
\]
Since $[e_0+e_1,e_i]=ie_i+(i-1)e_{i+1}$,
the linear map $\phi:S\to L$ defined by
\[
\phi(e_0+e_1)=X_1,\qquad
\phi(e_i)=Y_i,\quad 2\leq i\leq R,
\]
is a surjective Lie algebra homomorphism.

The automorphism $\exp(-\ad e_1)$ of the ambient
algebra preserves $\spann(e_2,\ldots,e_R)$ and sends
$e_0$ to $e_0+e_1$. Thus $L$ is a quotient of
$\C e_0\ltimes_\delta\spann(e_2,\ldots,e_R)$
by an ideal $J$ not containing $e_0$.
Since $J$ is invariant under $\ad e_0$, whose
eigenspaces are one-dimensional, $J$ is spanned
by a subset of $\{e_2,\ldots,e_R\}$.

Let $m$ be the largest such that $e_m\notin J$.
Since $\dim L=n$, $m\geq n$.
The products
\[
[e_i,e_{m-i}]=(m-2i)e_m
\]
imply that $e_i\notin J$ for $2\leq i\leq m-2$
with $2i\neq m$. If $m$ is even, the product
\[
[e_2,e_{m/2}]=\left(\frac m2-2\right)e_{m/2+2}
\]
also implies that $e_{m/2}\notin J$.
Thus, if $e_{m-1}\notin J$, then $m=n$ and
$L\cong\C e_0\ltimes_\delta K_2$, whereas if
$e_{m-1}\in J$, then $m=n+1$ and
$L\cong\C e_0\ltimes_\delta K_3$.

Conversely, in the solvable extension
$\C e_0\ltimes_\delta\mathfrak w_m$, take
\[
Y_1=e_0+e_1,\qquad Y_2=e_2+\frac32Y_1,\qquad
Y_{i+1}=\frac{[Y_1,Y_i]}{i-1}.
\]
Since $[Y_1,e_i]=ie_i+(i-1)e_{i+1}$, 
$Y_1,\ldots,Y_m$ form a basis of
$\C(e_0+e_1)\ltimes\spann(e_2,\ldots,e_m)$.
A direct computation gives the two products in
the table. Taking $m=n$, or taking $m=n+1$ and
factoring out $\C e_n$ after conjugation to the
Euler extension, gives the two required algebras.
In either case, the images of the $Y_i$ span the
quotient, and the first $n$ form a basis since any
dependence propagates by recurrence. In this basis
the highest-degree brackets are the Witt brackets.

\medskip
\noindent\underline{Case V.}
Recall that $n=10$. The Jacobi identity on  the tuple $(X_2, X_3, X_7)$ used in the
proof of Lemma~\ref{lem:11q0}, together with
$b=c=j=k=0$, gives
\[
\frac{13}{154}X_{11}
\in\spann( X_3,\ldots,X_{10}).
\]
Hence, $z_1=z_2=0$. So, by
Lemma~\ref{lem:derived-algebra}, we deduce $M=D(L)=\spann( X_3,\ldots,X_{10})$.

Solving the system of Jacobi identities considered
in Lemma~\ref{lem:qnonzero}, we find that all the
structure constants in \eqref{eq:structure-constants}
are uniquely determined by $z_{10}$, which satisfies
\[
(z_{10}-54)(11z_{10}-210)
(11z_{10}+360)(44z_{10}-1125)=0.
\]
Conversely, the multiplication determined by each
of these four solutions satisfies the Jacobi identity
and defines a negative filtered deformation of
$\mathfrak w_{10}$. Thus, by
Lemma~\ref{lem:determination}, we obtain the four
exceptional algebras in \textup{(iv)}.  

\bigskip

It remains to show that the algebras listed in the
statement have pairwise nonisomorphic nilradicals.
The nilradicals in \textup{(i)}, \textup{(ii)} and
\textup{(iii)} have dimensions $n$, $n-1$ and $n-2$,
respectively.

For the five nilradicals in \textup{(ii)}, the
dimensions of $\gamma_3(N)$ are, respectively,
\[
n-4,\quad n-5,\quad n-4,\quad n-6,\quad n-6.
\]
Moreover, $K_2$ and $K_3$ have centers of dimensions
two and one, respectively, whereas the second derived algebras of $\mathfrak w_{n-1}$ and
$K_1$ have dimensions $n-7$ and $n-8$, respectively.
Thus these five nilradicals are pairwise nonisomorphic.

The nilradicals in \textup{(iii)} are distinguished
by their nilpotency class, which is $r-1$.

Finally, for the four exceptional nilradicals, the pairs
$(\dim\gamma_3(N),\dim Z(N))$ are
\[
(2,2),\quad (1,3),\quad (2,3),\quad (1,2),
\]
whereas for the nilradicals in \textup{(iii)} with
$n=10$ they are $(4,2)$, $(3,3)$, $(2,2)$ and $(2,2)$.
In the only overlapping case, the center of $M_1$
is not contained in its derived algebra, whereas
$Z(N)\subseteq[N,N]$ for the corresponding
nilradicals in \textup{(iii)}.
\end{proof}

\begin{corollary}\label{cor:finitenfd}
The number of negative filtered deformations of
$\mathfrak w_n$, up to isomorphism, is $14$ for $n=10$
and $\lfloor n/2\rfloor+5$ for $n\geq11$.
\end{corollary}

\begin{corollary}\label{cor:dernfd}
Every negative filtered deformation $L$ of $\mathfrak w_n$,
for $n\geq10$, satisfies
$\dim\Der(L)\geq n$.
\end{corollary}
\begin{proof}
Since $L\rightsquigarrow\mathfrak w_n$  (see Remark~\ref{rem:degsfd}), we have
$\dim Z(L)\leq1$. If $Z(L)=0$, then
$\dim\Inn(L)=n$. Otherwise, since $L$ is solvable,
it admits an outer derivation by
\cite[Corollary~1]{togo}.
In either case, $\dim\Der(L)\geq n$.
\end{proof}

\section{Reduction of possible sources}
\label{sec:reduction}

In this section, for $n \geq 10$, we classify the non-nilpotent
Lie algebras $S$ such that $S \rightsquigarrow \mathfrak{w}_n$.
We show that every such $S$ is a negative filtered deformation
of $\mathfrak{w}_n$.

\begin{proposition}\label{prop:negative-extraction}
Let $n\geq10$ and let $S$ be a non-nilpotent complex Lie algebra
of dimension $n$. If $S\rightsquigarrow\mathfrak w_n$, then there
exists a non-nilpotent negative filtered deformation $M$ of
$\mathfrak w_n$ such that
$S\rightsquigarrow M\rightsquigarrow\mathfrak w_n$.
\end{proposition}

\begin{proof}
By the orbit-closure criterion
\cite[Theorem~1.2]{GO88oc}, in its formal power series formulation (see Lemma~\ref{lem:formal-degeneration}),
the degeneration $S\rightsquigarrow\mathfrak w_n$ gives a Lie bracket
$\mu_t$ whose structure constants lie in $\C[[t]]$ and whose
constant term is $\mu_{\mathfrak w_n}$. Over $\C((t))$, this
bracket is isomorphic to $\mu_S$. Hence
$\mu_t=g_t\cdot\mu_S$ for some $g_t\in\GL_n(\C((t)))$.

Write $X_1,\ldots,X_n$ for the fixed basis in which
$\mu_{\mathfrak w_n}(X_i,X_j)=(j-i)X_{i+j}$, with $X_k=0$ for $k>n$.
As in the proofs of Lemmas~\ref{lem:adapted-basis}
and~\ref{lem:determination}, after a change of basis over
$\C[[t]]$ that specializes to the identity at $t=0$,
we may assume that
\[
[X_1,X_i]_t=(i-1)X_{i+1}\qquad(2\leq i<n)
\]
and that the coefficient of $X_4$ in $[X_2,X_3]_t$ is zero.

Group the terms of $\mu_t-\mu_{\mathfrak w_n}$ by weight, assigning
weight $r=k-i-j$ to an $X_k$-term in $[X_i,X_j]_t$.
For each weight $r$ occurring in this difference, let $m_r$ be the
least order in $t$ among its nonzero coefficients of weight $r$.
Factoring $t^{m_r}$ from the component of weight $r$ gives
\[
\mu_t=\mu_{\mathfrak w_n}+\sum_r t^{m_r}\varphi_r(t),
\]
where $\varphi_r(t)$ is homogeneous of weight $r$, has coefficients
in $\C[[t]]$, and satisfies $\varphi_r(0)\ne0$.
Since $\mu_0=\mu_{\mathfrak w_n}$, each $m_r$ is positive.
Moreover, some negative weight must occur. Otherwise $\mu_t$ would be nilpotent, and since $\mu_t$ is isomorphic to $\mu_S$ over
$\C((t))$, this would imply that $S$ is nilpotent.

For a positive $\alpha\in \mathbb{Q}$, let $d$ be its
denominator. By the natural grading of $\mathfrak w_n$,
the map $A_t(X_i)=t^{\alpha i}X_i$ is an automorphism
of $\mathfrak w_n$ over $\C((t^{1/d}))$. Then
\[
A_t\cdot\mu_t=(A_tg_t)\cdot\mu_S
=\mu_{\mathfrak w_n}
+\sum_r t^{m_r+\alpha r}\varphi_r(t).
\]

Now, choose $\alpha=\min_{r<0}\frac{m_r}{-r}$. 
 For $r<0$, we have
$m_r+\alpha r\geq0$, with equality precisely when $r$ attains
the minimum. For $r\geq0$, we have $m_r+\alpha r>0$.
Thus the rescaled bracket has coefficients in
$\C[[t^{1/d}]]$, where $d$ is the denominator of $\alpha$.

Taking constant terms in $\C[[t^{1/d}]]$ gives a Lie bracket
\[
\mu_M=\mu_{\mathfrak w_n}
+\sum_{\substack{r<0\\ m_r+\alpha r=0}}\varphi_r(0).
\]

Since the rescaled bracket is isomorphic to $\mu_S$ over
$\C((t^{1/d}))$, it follows that
$S\rightsquigarrow M$. The minimum $\alpha$ is attained,
and the terms $\varphi_r(0)$ are nonzero and have distinct
weights. Therefore, we have $\mu_M\ne\mu_{\mathfrak w_n}$ in the fixed basis.
All the corrections have negative weight, so $M$ is a negative
filtered deformation of $\mathfrak w_n$. In particular,
$M\rightsquigarrow\mathfrak w_n$ by Remark~\ref{rem:degsfd}.

Suppose that $M$ is nilpotent. Then only Case~I in the proof of
Theorem~\ref{thm:negative-classification} can occur. Since the
rescaling used there is diagonal, $q=a=b=c=0$ in the fixed basis.
Lemma~\ref{lem:qzero-relations} therefore gives
\[
\mu_M(X_2,X_3)=X_5,\qquad \mu_M(X_2,X_5)=3X_7.
\]
Also, $\mu_M(X_1,X_n)=0$, since the adapted relations give
$X_n\in\gamma_{n-1}(M)$ and $\gamma_n(M)=0$.
By Lemma~\ref{lem:determination}, these three products give
$\mu_M=\mu_{\mathfrak w_n}$ in the fixed basis, contradicting
the surviving negative-weight term. Hence $M$ is non-nilpotent.
\end{proof}

\begin{lemma}\label{lem:toral-derivations}
Let $M=H\ltimes N$ be a Lie algebra, where $H$ is
abelian and acts diagonally on $N$ with one-dimensional
weight spaces and no zero weight. Then
\[
 \Der(M)=\ad(N)\oplus T
 \oplus\Hom(H,Z(M)),
\]
as vector spaces, where $T$ is the unique maximal torus
of $\Der(N)$ containing $\ad(H)|_N$, extended by zero
on $H$. 
\end{lemma}

\begin{proof}
By \cite[Proposition~3.1]{LL72}, we have
\[
 \Der(M)=Z^1(N,M)^H+
 \Hom(H,Z(M))+\Inn(M).
\]
The assumptions on the weights imply that
$Z^1(N,M)^H=\Der(N)^H=T$.
Since $\ad(H)\subseteq T$ and
$\Inn(M)=\ad(N)\oplus\ad(H)$, the asserted
decomposition follows.
\end{proof}

\begin{theorem}\label{thm:candidates}
Let $S$ be an $n$-dimensional non-nilpotent complex Lie algebra,
with $n\geq 10$. If $S\rightsquigarrow\mathfrak w_n$, then $S$
is a negative filtered deformation of $\mathfrak w_n$. Moreover, any degeneration from a Lie algebra to a non-nilpotent negative filtered deformation of $\mathfrak w_n$ is trivial.
\end{theorem}

\begin{proof}
By Proposition~\ref{prop:negative-extraction}, it suffices to show
that $S\rightsquigarrow M$ implies $S\cong M$ for every
non-nilpotent negative filtered deformation $M$ of $\mathfrak w_n$. By Theorem~\ref{thm:negative-classification}, we may
write $M=H\ltimes N$, where $N = M^{(1)}$ and $H$ is abelian and acts
on $N$ with one-dimensional nonzero weight spaces.
If $Z(M)=0$ and $\ad(H)|_N$ is a maximal torus of
$\Der(N)$, then $M$ is complete by
\cite[Proposition~4.1]{LL72}. Thus, we have
\[
 n\leq\dim\Der(S)\leq\dim\Der(M)=n,
\]
and Lemma~\ref{lem:monotone} yields $S\cong M$. Therefore, the only remaining cases are:
\begin{enumerate}[label=\textup{(\Alph*)}]
\item $(\C h\ltimes_\delta\mathfrak w_{n-2})\oplus\C$;
\item $(\C h_1\oplus\C h_2)\ltimes
      (\mathfrak w_p\oplus\mathfrak w_r)$,
      where $p+r=n-2$ and $1\leq p\leq r$;
\item the four exceptional algebras in
      Appendix~\ref{exceptional}, when $n=10$.
\end{enumerate}

Transporting $R=\Rad(S)$ to an ideal $R_0$ of $M$,
we obtain $S/R\rightsquigarrow M/R_0$.
Since $S/R$ is semisimple, hence unimodular, $M/R_0$ is unimodular \cite[Theorem 1, 12)]{Nesterenko}.
In all three cases, there exists $h\in H$ such that
$\ad h$ has strictly positive eigenvalues on $N$.
Since $\ad h$ vanishes on $H$, the unimodularity
of $M/R_0$ forces $N\subseteq R_0$.
Consequently,
$\dim S/R=\dim M/R_0\leq2$.
By semisimplicity, we have $S/R=0$, and hence $S$ is solvable.

Now, we may choose $h\in H$ and a basis
$v_1,\ldots,v_m$ of $N$, where $m=n-2$, such that
$[h,v_i]=a_iv_i$,
where the $a_i$ are positive and pairwise distinct, and
\begin{equation}\label{eq:weight-products}
 a_i+a_j=a_k
 \quad\Longleftrightarrow\quad
 [v_i,v_j]\in\C^*v_k,\qquad i<j.
\end{equation}  
Indeed, in (A) we take the Euler element, in (B) we
take $h=h_1+\sqrt{2}h_2$, and in (C) we take $h=h_2$
for the first three exceptional algebras and
$h=117h_1+4h_2$ for the fourth.
The assertion follows directly from their
multiplication tables.

By \cite[Proposition~1]{Gorbatsevich2012}, there exists
$x\in S$ such that $\ad x$ has the same spectrum as
$\ad h$, namely $\left\{\left\{0,0,a_1,\ldots,a_m\right\}\right\}$.
By Lie's theorem, $x\notin S^{(1)}$. Hence there exists
a codimension-one ideal $I$ such that $S=\C x\oplus I$.
Since $\ad x|_I$ has distinct eigenvalues
$\left\{\left\{0,a_1,\ldots,a_m\right\}\right\}$, the operator $\ad x$ is diagonalizable.

Put $H_S=\ker (\ad x)$ and let $u_i$ be an eigenvector
corresponding to $a_i$. Since $H_S$ is two-dimensional
and contains $x$ in its center, it is abelian.
By the derivation identity and the positivity of
the $a_i$, we have
\[
 S^{(1)}=\im (\ad x)
         =\spann(u_1,\ldots,u_m).
\]
Moreover, $\ad(H_S)$ commutes with $\ad x$ and hence
preserves its one-dimensional nonzero eigenspaces.
Thus $S=H_S\ltimes S^{(1)}$, where $H_S$ acts
diagonally on $S^{(1)}$.

Let $T_M$ and $T_S$ denote the spaces of diagonal
derivations of $M^{(1)}$ and $S^{(1)}$ in the respective
bases. By Lemma~\ref{lem:toral-derivations}, we have
\[
 \begin{aligned}
 &\dim\Der(M)=m+\dim T_M+2\dim Z(M),\\
 &\dim\Der(S)=m+\dim T_S+2\dim Z(S).
 \end{aligned}
\]
Now, by the derivation identity, we have
\[
 [u_i,u_j]\in\C^*u_k
 \quad\Longrightarrow\quad a_i+a_j=a_k.
\]
Hence, by \eqref{eq:weight-products}, every nonzero
product of $S^{(1)}$ corresponds to a nonzero product
of $M^{(1)}$. Consequently, every diagonal derivation
$v_i\mapsto d_iv_i$ of $M^{(1)}$ induces a diagonal
derivation $u_i\mapsto d_iu_i$ of $S^{(1)}$, since
the equations $d_i+d_j=d_k$ required for the latter
are already satisfied by the former. Therefore, we have $\dim T_S\geq\dim T_M$.

It remains to show that $\dim Z(S)=\dim Z(M)$.
If $Z(M)=0$, this follows by Lemma~\ref{lem:monotone}.
Otherwise, we are in case~\textup{(A)}. Since $\dim S^{(1)}=\dim M^{(1)}$, Lemma~\ref{lem:transport}
yields $S^{(1)}\rightsquigarrow M^{(1)}=\mathfrak w_m$.
Hence $S^{(1)}$ is filiform and non-metabelian. Since its weights are
$1,\ldots,m$, filiformity forces
$[u_1,u_i]\neq0$ for $2\leq i<m$.
Thus every diagonal derivation satisfies
$d_i=(i-2)d_1+d_2$ for $i\geq2$, and non-metabelianity
forces $d_2=2d_1$. Thus, we have $\dim T_S=1$.
Since $\ad(H_S)|_{S^{(1)}}\subseteq T_S$ is nonzero
and $\dim H_S=2$, we obtain $\dim Z(S)=1=\dim Z(M)$.

Therefore, $\dim\Der(M)\leq\dim\Der(S)\leq\dim\Der(M)$,
and $S\cong M$.
\end{proof}

\section{Non-existence of proper degenerations}
\label{sec:exclusion}

We now combine the results of the preceding sections to
show that the Lie algebras $\bb_n(\alpha,\beta)$ admit
no proper incoming degenerations. 
We first show that no nilpotent Lie algebra can properly
degenerate to $\bb_n(\alpha,\beta)$.

\begin{proposition}
\label{prop:no-nilpotent-source}
Let $n \ge 10$ and $\alpha, \beta \in \mathbb{C}$. If $S$ is a nilpotent Lie algebra and
$S\rightsquigarrow\bb_n(\alpha,\beta)$, then $S\cong\bb_n(\alpha,\beta)$.
\end{proposition}

\begin{proof}
Since the nilpotency class cannot increase under
degeneration and $\bb_n(\alpha,\beta)$ is filiform, $S$ must also be
filiform. As $\dim Z(S)=1$,
Lemma~\ref{lem:app-derivations} yields
\[
 \dim\Der(S)\geq\dim\Inn(S)+3
 =n+2=\dim\Der(\bb_n(\alpha,\beta)).
\]
Thus, by Lemma~\ref{lem:monotone}, the degeneration
cannot be proper.
\end{proof}

\begin{corollary}\label{cor:GOcor}
    The family $\bb_n(\alpha,\beta)$ contains a counterexample to Conjecture~\ref{GOconjecture}.
\end{corollary}
\begin{proof}
By Proposition~\ref{prop:no-nilpotent-source}, a nilpotent source is not possible. Since $\bb_n(\alpha,\beta) \rightsquigarrow \mathfrak w_n$, Theorem~\ref{thm:candidates} applies: if $S\rightsquigarrow \bb_n(\alpha,\beta)$, then $S$ is a negative filtered deformation of $\mathfrak w_n$. Hence, by Corollary~\ref{cor:finitenfd}, there are
only finitely many possible sources of proper degenerations
to members of the family $\bb_n(\alpha,\beta)$.
By Corollary~\ref{cor:dernfd}, their orbit closures
have boundaries of dimension at most $n^2-n-1$, see \cite[Proposition p. 53]{Borel1991},
whereas the closure of the union of the orbits of $\bb_n(\alpha,\beta)$ has dimension $n^2-n$ (see Corollary~\ref{cor:familynonrigid}). 
Thus a generic member of the family admits no proper
incoming degeneration.
\end{proof}

In Theorem~\ref{thm:family-no-incoming} we prove that in fact any algebra in the family $\bb_n(\alpha,\beta)$ is a counterexample to the Grunewald--O'Halloran conjecture.

\begin{theorem}\label{thm:family-no-incoming}
Let $n\ge10$ and $\alpha,\beta\in\C$. If $S\rightsquigarrow
\bb_n(\alpha,\beta)$, then $S\cong\bb_n(\alpha,\beta)$.
\end{theorem}

\begin{proof}
Write $\bb=\bb_n(\alpha,\beta)$ and suppose that
$S\rightsquigarrow\bb$ is proper.
By Proposition~\ref{prop:no-nilpotent-source}, $S$ is
non-nilpotent. Since $\bb\rightsquigarrow\mathfrak w_n$,
Theorem~\ref{thm:candidates} implies that $S$ is a
negative filtered deformation of $\mathfrak w_n$.
{We first consider the following cases of
Theorem~\ref{thm:negative-classification}.}

\medskip
\noindent\underline{$\C h\ltimes
(\mathfrak w_{n-2}\oplus\C z)$.}
Write $e_0=h$ and consider the linear shifts $T_k(e_i)=e_{i+k}$, $T_k(z)=0$,
for $0\leq k\leq n-2$, together with the maps
$h\mapsto z$ and $z\mapsto z$ vanishing on the remaining
basis vectors, are linearly independent $\frac{1}{2}$-derivations of $S$.
On the other hand, a direct computation using
\eqref{eq:app-family} gives $\dim\hder(\bb)=n$.
Thus
\[
n+1\leq\dim\hder(S)>\dim\hder(\bb)=n,
\]
contradicting Lemma~\ref{lem:monotone}.

\medskip
\noindent\underline{$\C h\ltimes_\delta K_1$.}
For $b\in \C$, a degeneration $K_1\rightsquigarrow I_b$ would give
$K_1\cong I_b$, since $I_b$ degenerates to $K_1$ by the grading, see Remark~\ref{rem:degsfd}. This contradicts
characteristic nilpotence of $I_b$. Thus transport and grading again imply
$K_1\rightsquigarrow I_\infty$.

Identifying the bases $h,e_1,e_3,\ldots,e_n$
of $S$ and $X_1,\ldots,X_n$ of $\bb$, the flag $F^\bullet$
is a common flag of ideals. By the previous argument
and Proposition~\ref{prop:app-ideals}, the hypotheses of
Lemma~\ref{lem:borel-flag} are satisfied. It suffices
to show that $\mu_{\bb}\notin\mathcal R=
\overline{\mathcal B\cdot\mu_S}$, where $\mathcal B$
is the Borel subgroup preserving $F^\bullet$.

The structure constants of every law
in $\mathcal R$ satisfy the equation $P=0$, where
\[
\begin{aligned}
P:={}&c_{35}^{8}c_{46}^{10}
(c_{45}^{9}c_{23}^{5}+c_{36}^{9}c_{24}^{6})+c_{45}^{9}c_{34}^{7}c_{37}^{10}c_{26}^{8}
-5c_{45}^{9}c_{46}^{10}c_{23}^{4}c_{34}^{8}+c_{35}^{8}c_{24}^{5}
(c_{36}^{9}c_{45}^{10}-c_{45}^{9}c_{36}^{10}).
\end{aligned}
\]
Indeed, in an arbitrary triangular basis of $S$, write
\[
Y_2=a_{22}e_1+\sum_{k=3}^n a_{k2}e_k,\qquad
Y_i=\sum_{k=i}^n a_{ki}e_k,\quad 3\leq i\leq n,
\]
where $a_{ii}\neq0$.
Computing the structure constants in this basis and
substituting them into $P$
yields $P=0$. Hence $P$ vanishes on $\mathcal B\cdot\mu_S$
and therefore on $\mathcal R$. However, we have $P(\mu_{\bb})=44\neq0$.
Consequently, $\mu_{\bb}\notin\mathcal R$ and $S\not\rightsquigarrow \bb$, as required.   

\medskip
\noindent\underline{$\C h
\ltimes K_2$.} 
Since $\dim K_2^{(1)}=n-4<n-3=\dim I_b^{(1)}$ for $b\in \C$, transport gives
$K_2\rightsquigarrow I_\infty$. But we have $I_\infty\rightsquigarrow K_2$, as in Remark~\ref{rem:degsfd}.
It follows that $K_2\cong I_\infty$, a contradiction since
$I_\infty$ is characteristically nilpotent and $K_2$ admits $\delta$.

\medskip
\noindent\underline{$(\C h_1\oplus\C h_2)\ltimes
(\mathfrak w_p\oplus\mathfrak w_r)$, $2\leq p\leq4$.}
The linear shifts on each factor, extended by zero
on the other, give $n$ linearly independent
$\frac12$-derivations of $S$.
Moreover, since $p\leq4$, the map
$D(e_1)=e_2$, vanishing on the remaining basis
vectors, is a $\frac12$-derivation of the first
factor. Indeed, $[e_2,e_j]=0$ for every $j\geq2$
and $[h_1,e_2]=2e_2$.
Since $D(h_1)=0$, it is independent of the shifts.
Thus
\[
 \dim\hder(S)\geq n+1>n=\dim\hder(\bb),
\]
contradicting Lemma~\ref{lem:monotone}.

\medskip
\noindent\underline{Exceptional algebras.}  
Let $S=(\C h_1\oplus\C h_2)\ltimes M_i$. By
Table~\ref{tab:exceptional-weights}, $Z(S)=0$ and the weight
spaces are one-dimensional. Hence the torus in
Lemma~\ref{lem:toral-derivations} consists of the diagonal derivations
of $M_i$. A diagonal map $D(v_j)=a_jv_j$ is a derivation 
when $a_\ell=a_j+a_k$ whenever $[v_j,v_k]$ is a nonzero multiple
of $v_\ell$.
Thus, for $i=2,3,4$, the torus has at least dimension four and, by Lemma~\ref{lem:toral-derivations},
$\dim\Der(S) \geq 12=\dim\Der(\bb)$. By Lemma~\ref{lem:monotone},
this excludes a proper degeneration $S\rightsquigarrow\bb$.

For $i=1$, take $J=\spann(v_7,v_8)$. As above, $S/J$ has at least six inner and four
diagonal derivations, so $\dim\Der(S/J)\ge10$.
By transport and Proposition~\ref{prop:app-ideals},
$S/J\rightsquigarrow \bb/\spann(X_9,X_{10})$. In the target write $DX_1=\sum a_jX_j$, $DX_2=\sum b_jX_j$.
The recursion with $X_1$ determines the rest of $D$, and the products
$(2,3),(2,5)$ give the relations $a_1=a_2=b_1=b_2=b_4=0$ and $a_4=2b_5$.
Thus it has derivation dimension at most $16-6=10$.
Since $S/J$ is non-nilpotent and $\bb/\spann(X_9,X_{10})$ is nilpotent, this
contradicts strictness in Lemma~\ref{lem:monotone}.

\medskip
\noindent\underline{The remaining cases.}
Suppose now that $S$ is one of the algebras
\[
 \C h\ltimes_\delta\mathfrak w_{n-1},\qquad
 \C h\ltimes_\delta K_3,\qquad
 (\C h_1\oplus\C h_2)\ltimes
 (\mathfrak w_p\oplus\mathfrak w_r),
\]
where $p=1$ or $p\geq5$ in the last case.
We shall show that, in each of these cases, a degeneration to
$\bb_n(\alpha,\beta)$ yields a degeneration to every member
of the family.

By Lemma~\ref{lem:formal-degeneration}, there exists a Lie bracket
$\mu_t$ over $\C[[t]]$ with constant term $\mu_{\alpha,\beta}$,
isomorphic to $\mu_S$ over $\C((t))$. Since
$\mu_{\alpha,\beta}-\mu_{\mathfrak w_n}$ has strictly positive weights,
we may proceed as in the proof of
Proposition~\ref{prop:negative-extraction} to obtain
\[
 \nu_t=A_z\cdot\mu_{t^d},\qquad A_z(X_i)=z^iX_i,\qquad z=ct^e,
\]
where $d,e$ are positive integers and the constant term of $\nu_t$
is the law of a non-nilpotent negative filtered deformation $M$ of
$\mathfrak w_n$. Hence $M\cong S$ by Theorem~\ref{thm:candidates}.

We use the generators of Cases~II and~IV in the proof of
Theorem~\ref{thm:negative-classification}. Since the factor $c\in\C^*$
amounts to replacing $X_i$ by $c^{-i}X_i$ in $M$, we may assume
the normalization used there, with a further division of $X_i$
by $2^i$ in Case~II. Put $\epsilon=1$ in Case~II and $\epsilon=0$
in Case~IV. In $\nu_t$ take
\[
 E_1=X_1,\qquad E_2=X_2-(\tfrac32-\epsilon)X_1,\qquad
 E_{i+1}=\frac{[E_1,E_i]-(i-\epsilon)E_i}{i-1}\quad(2\leq i<n).
\]
The basis $z^iX_i$ gives $\mu_{t^d}$. Since $E_i-X_i\in F_{i-1}$
by induction, the change from $z^iX_i$ to $z^iE_i$ is the identity
modulo $t$. Thus the latter basis has constant term
$\mu_{\alpha,\beta}$.

To see how to vary the parameters, recall that in $\bb$ we have
\[
 [X_2,X_3]=X_5,\qquad
 [X_3,X_4]=X_7-3X_{n-2}-3\alpha X_{n-1}-3\beta X_n.
\]
We shall vary the second generator so that, in the constant term,
only the last two coefficients of the second product change.

Put $Y_1=E_1$, $Y_2=E_2+v$ and define the remaining $Y_i$ by
the same recursion. In this basis, the coefficients of weight greater
than $g=n-9$ in the two products are
\[
 C(v)=(c_{23}^{n-3},c_{23}^{n-2},c_{23}^{n-1},c_{23}^{n},
       c_{34}^{n-1},c_{34}^{n}).
\]
Let $L(v)$ be the linear part of $C(v)$ in the coordinates of $v$
at $t=0$. We first show that $L\colon M\to\C^6$ is surjective.

In $M$ continue the recursion for the $E_i$ beyond $n$.
The models in Section~4 give
\[
 [E_i,E_j]=(j-i)(E_{i+j}+\epsilon E_{i+j-1})\qquad(i,j\ge2).
\]
To compute the column $L(E_j)$, replace $E_2$ by $E_2+uE_j$ and write $V_k$
for the coefficient of $u$ in $Y_k$. Starting with $V_2=E_j$, each
term $E_m$ in $V_k$ contributes
\[
 \frac{m-k}{k-1}E_m+\frac{m-1}{k-1}E_{m+1}
\]
to $V_{k+1}$. The first four entries of $L(E_j)$ are the last four coordinates of
the following vector for $i=2$, and the other two are its last two
coordinates for $i=3$
\[
 [V_i,E_{i+1}]+[E_i,V_{i+1}]-V_{2i+1}-\epsilon V_{2i}.
\]
Indeed, the last two terms account for expressing the product in
the new basis. For instance, $V_3=(j-2)E_j+(j-1)E_{j+1}$.
Take $j=n-6,\ldots,n$ in increasing order, omitting $n$ in Case~II
and $n-5$ in Case~IV. Denote the determinant of these six columns by $\Delta$.
We need to express $E_{n+1},\ldots,E_{n+4}$ in the basis
$E_1,\ldots,E_n$, and also $E_{n+5}$ in Case~IV. Put
$(x)_k=x(x+1)\cdots(x+k-1)$ and $f(x)=x(x-2)(x-3)(x-4)$.

\medskip
\noindent\textit{Case~II.}
Write $e_i=x^i$ in each factor, $e_0=h$ and $q=x/(1-x)$.
Since $\delta q=q+q^2$, the generators of Case~II give
\[
 E_i=\big(q^{i-1},(-1)^i(1+q)^{i-1}\big),
\]
with the larger factor first. For a single factor keep only the
first component and put $p=-1$, $r=n-1$. If both factors retain
$e_1$, or there is just one factor, the binomial theorem gives
\[
 E_m=-\sum_{k=1}^{p+1}\binom{p+1}{k}E_{m-k}\qquad(m>n).
\]
Indeed, the two components of the relation are divisible by
$q^{m-p-2}$ and $q^{p+1}$, respectively, and $m-p-2>r$.
Reduce in decreasing order of $m$. Expanding gives
\[
 \Delta=\frac{(g)_6}{2400}f(p)f(r)\ne0.
\]
If $p=1$ and the smaller factor retains $e_2$ instead of $e_1$,
then $E_m=(0,(-1)^m(e_0+\binom m2e_2))$ for $m\ge n-1$.
Expressing these vectors in $E_{n-1},E_n$ gives
\[
 \Delta=\frac{2(g)_6}{25(n-1)^2}f(n-3)\ne0.
\]

\medskip
\noindent\textit{Case~IV.}
Here $E_1=e_0+e_1$ and $E_i=e_i$ for $i\ge2$ before taking the
quotient. Since $\exp(-\ad e_1)$ sends $e_n$ to $e_n-(n-1)e_{n+1}$,
we have $E_{n+1}=E_n/(n-1)$ and $E_m=0$ for $m>n+1$. Substitution gives
\[
 \Delta=\frac{g(g+4)(g)_8(g+3)_4}{14400}
 (g^4+14g^3+80g^2+292g+456)>0.
\]

\medskip
Thus $L$ is surjective in all three cases. We can now prescribe
the parameters. Let $\alpha',\beta'\in\C$. Since passing from $Y_i$
to $Z_i=z^iY_i$ divides a coefficient of weight $r$ by $z^r$, we seek
$v$ divisible by $z^{g+1}$ such that
\[
 C(v)-C(0)=
 (0,0,0,0,-3(\alpha'-\alpha)z^{g+1},-3(\beta'-\beta)z^{g+2}).
\]
Indeed, $C(v)$ is a power series in $t$ and the coordinates of $v$,
since the basis matrix is invertible at $t=0$, $v=0$. Thus for
$v\equiv0\pmod t$ and $k\geq1$ we have
\[
 C(v+t^kw)\equiv C(v)+t^kL(w)\pmod{t^{k+1}}.
\]
Starting with $v=0$, surjectivity of $L$ allows us to choose $w$
successively for $k=e(g+1),e(g+1)+1,\ldots$ so that the required
equality holds modulo $t^{k+1}$ at each step. This gives the desired
$v$ over $\C[[t]]$.

It remains to check the constant term in the basis $Z_i$.
Since $Y_i\equiv E_i\pmod{z^{g+1}}$, the change in each coefficient
of weight $r\leq g$ after division by $z^r$ is divisible by
$z^{g+1-r}$. Hence all such coefficients retain their constant
terms. This settles every product with index sum at least nine and,
by our choice of $v$, also the products $(2,3)$ and $(3,4)$.

Finally, $[Z_1,Z_i]=(i-1)Z_{i+1}+z(i-\epsilon)Z_i$ for $2\leq i<n$.
Applying $\ad Z_1$ to the products $(2,3),(2,4),(3,4),(2,5)$ and
using the Jacobi identity determines $[Z_2,Z_4]$, $[Z_2,Z_5]$,
$[Z_3,Z_5]$, $[Z_2,Z_6]$ successively. Thus all structure constants
belong to $\C[[t]]$ and the constant term is $\mu_{\alpha',\beta'}$.

Consequently, $S\rightsquigarrow\bb_n(\alpha',\beta')$ for every
$\alpha',\beta'\in\C$. Since $S$ is non-nilpotent, all these
degenerations are proper, contradicting Corollary~\ref{cor:GOcor}.
\end{proof}

\section{The main theorem}
\label{sec:theorem}

We now turn to positive filtered deformations of $\mathfrak w_n$.
Although these deformations are classified for $n\geq16$
by Millionshchikov~\cite{Millionshchikov2006}, a complete
classification is not needed for our purposes. The following
result suffices. We assume $n\geq 10$.

\begin{lemma}\label{lem:positive-normal-form}
Let $L$ be a positive filtered deformation of $\mathfrak w_n$. Then $L$
admits an adapted basis $X_1, \ldots, X_n$ such that $[X_2,X_3]=X_5$.
In that basis, its multiplication is uniquely determined by
\[
 [X_2,X_5]=3X_7+\sum_{r=1}^{n-7}c_rX_{7+r}.
\]
\end{lemma}

\begin{proof}
Construct an adapted basis as in Lemma~\ref{lem:adapted-basis}.
At each positive weight $r$, replacing $X_1,X_2$ by
$X_1+aX_{r+1},X_2+aX_{r+2}$ and defining the remaining
vectors recursively changes the coefficient of $X_{r+5}$
in $[X_2,X_3]-X_5$ by $-a(r^2+r+6)/6$.
Thus all these coefficients can be eliminated successively.

For uniqueness, the first nonzero homogeneous component
of the difference of two such multiplications is a
$2$-cocycle of $\mathfrak w_n$ vanishing on
$(X_1,X_i)$, $(X_2,X_3)$ and $(X_2,X_5)$.
The argument of Lemma~\ref{lem:determination} shows
that this component is zero, a contradiction.
\end{proof}

\begin{lemma}\label{lem:strong-cn-quotients}
Let $L$ be a positive filtered deformation of $\mathfrak w_n$.
If $L/F^{m+1}$ is strongly characteristically nilpotent
for some $10\leq m\leq n$, then so is $L$.
\end{lemma}
\begin{proof}
A nilpotent Lie algebra $A$ is characteristically
nilpotent whenever $A/J$ is characteristically nilpotent
for some characteristic ideal $J\subseteq[A,A]$.
Indeed, every semisimple derivation of $A$ then acts
trivially on $A/[A,A]$ and is therefore zero.
Thus it suffices to show that $F^{m+1}$ is a
characteristic ideal of $L$ and of each of its
codimension-one ideals, contained in their respective
derived algebras.

For $L$ and $I_b$ this follows from their
lower central series. For $I_\infty$, note that
\[
 F^{11}=[F^5,F^5],\qquad F^{12}=[F^5,F^7]
\]
are characteristic, since $F^5=\gamma_2(I_\infty)$
and $F^7=\gamma_3(I_\infty)$. As
$[I_\infty,F^j]=F^{j+2}$, every $F^j$ with $j\geq11$
is characteristic in $I_\infty$.
The assertion follows.
\end{proof}

\begin{proof}[\bf Proof of the main theorem]
By Lemma~\ref{lem:positive-normal-form}, we may assume that
\[
 [X_2,X_5]=3X_7+\sum_{r=1}^{n-7}c_rX_{7+r}.
\]
We show $L$ is strongly characteristically
nilpotent if and only if $(c_1,\ldots,c_{n-9})\neq0$.
Indeed, if $c_1=\cdots=c_{n-9}=0$, then
$L=\bb_n(c_{n-8},c_{n-7},0)$,
which is not strongly characteristically nilpotent by
Proposition~\ref{prop:gammacase} and Lemma~\ref{lem:positive-normal-form}.
Otherwise, putting $g=\min\{r:c_r\neq0\}$ and $m=g+9$,
we obtain
\[
 L/F^{m+1}
 \cong\bb_m(c_{g+1},c_{g+2},c_g)
 \cong\bb_m(\alpha,\beta)
\]
for some $\alpha,\beta\in\C$.
Hence, the algebra $L$ is strongly characteristically nilpotent by
Proposition~\ref{prop:gammacase} and
Lemma~\ref{lem:strong-cn-quotients}.

\medskip
\noindent\textit{($\Rightarrow$)}
Suppose that $L$ is not strongly characteristically
nilpotent. We shall prove that
$S=\C h\ltimes_\delta K_1$ degenerates to $L$. 
By the proof of
Proposition~\ref{prop:gammacase}, we may choose a basis
$X_1,\ldots,X_n$ compatible with the filtration of $L$
such that
\[
 [X_i,X_j]_L=(j-i)X_{i+j},
 \qquad i,j\in\Lambda:=\{1,3, 4,\ldots,n\}.
\]
In this notation, the multiplication of $S$ is given by
\[
 [h,X_i]_S=iX_i,\qquad
 [X_i,X_j]_S=(j-i)X_{i+j},
 \qquad i,j\in\Lambda.
\]

For $t\in\C$, define a Lie algebra law $\mu_t$ by
\[
 \begin{aligned}
 \relax[X_2,X_i]_t&=[X_2,X_i]_L+tiX_i,\\
 [X_i,X_j]_t&=(j-i)X_{i+j},
 \qquad i,j\in\Lambda.
 \end{aligned}
\]
This is indeed a Lie algebra law, since the map
$\delta$ is a derivation of the ideal
spanned by the $X_i$ with $i\in\Lambda$.
Clearly, $\lim_{t\to0}\mu_t=\mu_L$.
Moreover, for $t\neq0$, 
the restriction of $\ad_{\mu_t}X_2$ to $I_0$ is
triangular with distinct eigenvalues $ti$, $i\in\Lambda$.
Hence we may choose a basis of eigenvectors $\{Y_i:i\in\Lambda\}$
of $I_0$ such that
\[
 [X_2,Y_i]_t=tiY_i,\qquad
 Y_i\equiv X_i\pmod{F^{i+1}}.
\]
In particular, we have $[t^{-1}X_2,Y_i]_t=iY_i$.
Furthermore, the Jacobi identity gives
\[
 [X_2,[Y_i,Y_j]_t]_t=t(i+j)[Y_i,Y_j]_t.
\]
Thus $[Y_i,Y_j]_t=c_{ij}Y_{i+j}$ if $i+j\in\Lambda$,
and is zero otherwise. Since
\[
 [Y_i,Y_j]_t\equiv[X_i,X_j]_t
 =(j-i)X_{i+j}\pmod{F^{i+j+1}},
\]
we obtain $c_{ij}=j-i$. Therefore, the basis
$\{t^{-1}X_2,Y_1,Y_3,\ldots,Y_n\}$ satisfies the multiplication relations of $S$. Hence
$(L,\mu_t)\cong S$ for every $t\neq0$, and 
$S\rightsquigarrow L$.

\medskip
\noindent\textit{($\Leftarrow$)}
Conversely, suppose that $L$ is strongly characteristically nilpotent
and let $S\rightsquigarrow L$. If $S$ is nilpotent, then
it is filiform, and Lemmas~\ref{lem:monotone} and
\ref{lem:app-derivations} give
\[
 n+2\leq\dim\Der(S)\leq\dim\Der(L)
 <\dim\Der(\mathfrak w_n)=n+3.
\]
Hence $S\cong L$.
So assume $S$ is non-nilpotent. Since
$S\rightsquigarrow L\rightsquigarrow\mathfrak w_n$,
Theorems~\ref{thm:candidates} and
\ref{thm:negative-classification} imply that $S$ is
solvable and $\dim\gamma_k(S)\geq n-2$ for all $k\geq2$.
By Lie's theorem, $S$ admits an ideal $J$ of dimension
$n-m$. Note that $S/J$ is non-nilpotent, because no term of the lower central
series of $S$ is contained in $J$. Transporting $J$ to the unique ideal of $L$
of that dimension, we obtain
\[
 S/J\rightsquigarrow L/F^{m+1}
 \cong\bb_m(\alpha,\beta).
\]
By Theorem~\ref{thm:family-no-incoming}, we have $S/J\cong \bb_m(\alpha,\beta)$. So $S/J$ is nilpotent, a contradiction.
\end{proof}

\newpage

\appendix

\section{Multiplication tables}
\label{app:multiplication}

We record the brackets of the Lie algebras that appear in this paper.
Throughout this appendix, brackets are listed up to skew-symmetry.

\subsection{The family \texorpdfstring{$\bb_n(\alpha,\beta)$}{b(n; alpha, beta)}}

Let $X_1,\ldots,X_n$ be the defining basis of $\bb_n(\alpha,\beta)$,
and set $X_k=0$ for $k>n$. For every pair $1\leq i<j\leq n$
other than the seven listed below, the bracket is given by the
truncated Witt formula
\[
[X_i,X_j]=(j-i)X_{i+j}.
\]
The seven exceptional brackets are
\[
\begin{aligned}
{[X_2,X_5]} &= 3X_7+X_{n-2}+\alpha X_{n-1}+\beta X_n,\\[4pt]
{[X_2,X_6]} &= 4X_8+\frac{n-3}{2}X_{n-1}
                     +\frac{n-2}{2}\alpha X_n,\\[4pt]
{[X_2,X_7]} &= 5X_9+\frac{5n^2-19n+6}{42}X_n,\\[8pt]
{[X_3,X_4]} &= X_7-3X_{n-2}-3\alpha X_{n-1}-3\beta X_n,\\[4pt]
{[X_3,X_5]} &= 2X_8-(n-3)X_{n-1}-(n-2)\alpha X_n,\\[4pt]
{[X_3,X_6]} &= 3X_9-\frac{2n^2+5n-48}{21}X_n,\\[8pt]
{[X_4,X_5]} &= X_9-\frac{13n^2-125n+318}{42}X_n.
\end{aligned}
\]

\subsection{The exceptional negative filtered deformations}
\label{exceptional}

The four exceptional deformations of $\mathfrak w_{10}$ have the form
\[
L=(\C h_1\oplus\C h_2)\ltimes M_i,
\qquad 1\leq i\leq 4.
\]
We compute the brackets in the adapted basis using the recurrence
\eqref{eq:witt-recurrence}. Table~\ref{tab:exceptional-extensions}
lists the nonzero brackets $[v_j,v_k]$, with $j<k$, in the basis
$v_1,\ldots,v_8$ of each nilradical $M_i$.
The commuting elements $h_1$ and $h_2$ act diagonally on $M_i$ by
\[
[h_1,v_j]=\lambda_j v_j,\qquad
[h_2,v_j]=\mu_j v_j,
\qquad 1\leq j\leq 8.
\]
For each $M_i$, the rows $\lambda$ and $\mu$ of
Table~\ref{tab:exceptional-weights} give the corresponding eigenvalues.

\begin{table}[ht]
\centering
\renewcommand{\arraystretch}{1.5}
\begin{tabular}{c|l}
$M_1$ &
$\begin{aligned}
\relax[v_1,v_2]&=v_3, & [v_1,v_5]&=v_6, &
[v_1,v_6]&=v_7, & [v_1,v_7]&=v_8,\\
[v_2,v_5]&=v_7, &
[v_2,v_6]&=\tfrac{248}{251}v_8, &
[v_3,v_5]&=\tfrac{3}{251}v_8
\end{aligned}$\\
\noalign{\vskip 4pt}
\hline
$M_2$ &
$\begin{aligned}
\relax[v_2,v_3]&=v_1, & [v_3,v_4]&=v_2, &
[v_4,v_6]&=v_5, & [v_6,v_7]&=v_8
\end{aligned}$\\
\hline
$M_3$ &
$\begin{aligned}
\relax[v_3,v_6]&=v_1, & [v_4,v_5]&=v_1,&
[v_4,v_6]&=v_2, & [v_5,v_7]&=v_3,&
[v_6,v_7]&=v_4
\end{aligned}$\\
\hline
$M_4$ &
$\begin{aligned}
\relax[v_1,v_6]&=v_2, & [v_3,v_4]&=v_1,&
[v_3,v_5]&=v_2, & [v_4,v_6]&=v_5,&
[v_6,v_7]&=v_8
\end{aligned}$\\
\end{tabular}
\vspace{4pt}
\caption{Nonzero brackets of the exceptional nilradicals.}
\label{tab:exceptional-extensions}
\end{table}

\begin{table}[!ht]
\centering
\small
\renewcommand{\arraystretch}{1.4}
\setlength{\tabcolsep}{3pt}
\begin{tabular}{cc|rrrrrrrr}
 & & $v_1$ & $v_2$ & $v_3$ & $v_4$
 & $v_5$ & $v_6$ & $v_7$ & $v_8$\\
\hline
$M_1$ & $\lambda$
& 1 & 2 & 3 & 4 & 23 & 24 & 25 & 26\\
& $\mu$
& 1 & 2 & 3 & 6 & 177 & 178 & 179 & 180\\
\hline
$M_2$ & $\lambda$
& -109 & -68 & -41 & -27 & -11 & 16 & 217 & 233\\
& $\mu$
& 3551 & 2050 & 1501 & 549 & 625 & 76 & 46909 & 46985\\
\hline
$M_3$ & $\lambda$
& -332 & -294 & -231 & -193 & -139 & -101 & -92 & 662\\
& $\mu$
& 26629 & 23589 & 18573 & 15533
& 11096 & 8056 & 7477 & 150737\\
\hline
$M_4$ & $\lambda$
& -411 & -302 & -214 & -197 & -88 & 109 & 1622 & 1731\\
& $\mu$
& 13935 & 10762 & 8132 & 5803
& 2630 & -3173 & 869828 & 866655\\
\end{tabular}
\vspace{4pt}
\caption{Eigenvalues of the complementary derivations.}
\label{tab:exceptional-weights}
\end{table}

\section{Counterexamples in the literature}
\label{app:literature}

In this section we apply the main theorem to two families of
filiform Lie algebras from the literature.

\subsection{The family \texorpdfstring{$\f_n$}{f\_n}}

For $n\geq13$, let $\f_n$ be the Lie algebra over $\C$ introduced
by Burde, Eick and de Graaf~\cite[Sec.~5]{BEdG}.

\begin{proposition}\label{prop:burde}
For every $n\geq13$, the Lie algebra $\f_n$ is a counterexample
to the Grunewald--O'Halloran conjecture.
\end{proposition}
\begin{proof}
Let $e_1,\ldots,e_n$ be the defining basis and put $X_1=e_1$,
$X_i=e_i/(6(i-2)!)$ for $2\leq i\leq n$. By the structure constants
in~\cite[Sec.~4]{BDB21}, the weight-zero part is the Witt
bracket. The remaining terms have weight $n-11$, with an
additional component of weight $4$ if $n=13$. Thus $\f_n$ is
a positive filtered deformation of $\mathfrak w_n$.

In this adapted basis we have
\[
 [X_2,X_3]=X_5,\qquad
 [X_2,X_5]=3X_7-\frac{(n-6)!}{36}X_{n-4}.
\]
Hence Lemma~\ref{lem:positive-normal-form} gives
\[
 \f_n/F^{n-1}\cong
 \bb_{n-2}\left(0,0,-\frac{(n-6)!}{36}\right).
\]
Since the third parameter is nonzero, this quotient is strongly
characteristically nilpotent by Proposition~\ref{prop:gammacase},
and so is $\f_n$ by Lemma~\ref{lem:strong-cn-quotients}.
\end{proof}

\subsection{The family \texorpdfstring{$L_p$}{L\_p}}

For $p=(p_{10},\ldots,p_{13})\in\C^4$, let $L_p$ be the Lie
algebra obtained from $\f_{20}$ by adding $\sum_{s=10}^{13}p_sP_s$
to its bracket $\mu_{\f_{20}}$, as in~\cite[Part~3, Sec.~2]{Tang26}.
The algebra with $p=(e,e^{\sqrt{2}},e^{\sqrt{3}},e^{\sqrt{5}})$
was claimed there to be a counterexample to the Grunewald--O'Halloran
conjecture in dimension $20$.

\begin{proposition}\label{prop:tang}
For every $p\in\C^4$, the Lie algebra $L_p$ is a counterexample
to the Grunewald--O'Halloran conjecture.
\end{proposition}
\begin{proof}
In the adapted basis for $\f_{20}$ above, each $P_s$ has weight
$s\geq10$ and vanishes on $(X_1,X_i)$ and $(X_2,X_3)$. Thus
$L_p$ is a positive filtered deformation of $\mathfrak w_{20}$.
In $L_p/F^{19}$ the weight-$9$ term of $[X_2,X_5]$ gives the
third parameter $\gamma=-14!/36\ne0$, so the argument of
Proposition~\ref{prop:burde} applies.
\end{proof}

\section*{Acknowledgements}
The first author acknowledges the support of the Junta de
Andalucía through the research group FQM336 and expresses
his gratitude to the Institute for Advanced Study in
Mathematics (IASM) at Harbin Institute of Technology for the invitation and warm hospitality during his research visit in July 2026. The second author was supported by the Basic Research Program of Jiangsu (BK20251784).

ChatGPT was used to explore viable proof strategies and conduct literature searches. The ideas, mathematical arguments and results were written, developed and verified independently by the authors.

\bibliographystyle{abbrv}
\bibliography{references}

\end{document}